\documentclass[11pt,letterpaper,reqno]{amsart}
\usepackage{iftex,amssymb}
\usepackage{booktabs,array}
\ifPDFTeX
  \usepackage[T1]{fontenc}
  \usepackage{lmodern}
\fi
\usepackage[
  hyperfootnotes=false, colorlinks, linkcolor={blue}, citecolor={magenta},
  filecolor={blue}, urlcolor={blue}, plainpages=false, pdfpagelabels
]{hyperref}
\calclayout
\allowdisplaybreaks[2]
\numberwithin{equation}{section}
\newtheorem{theorem}{Theorem}[section]
\newtheorem{proposition}[theorem]{Proposition}
\newtheorem{lemma}[theorem]{Lemma}
\newcommand{\C}{\mathbb C}
\newcommand{\Z}{\mathbb Z}
\newcommand{\Q}{\mathbb Q}
\newcommand{\R}{\mathbb R}
\newcommand{\A}{\mathbb A}
\newcommand{\Hh}{\mathbb H}
\newcommand{\eps}{\varepsilon}
\newcommand{\e}{\mathrm e}
\newcommand{\ii}{\mathrm{i}}
\newcommand{\cF}{\mathcal F}
\DeclareMathOperator{\Sp}{Sp}
\DeclareMathOperator{\SL}{SL}
\DeclareMathOperator{\GL}{GL}
\DeclareMathOperator{\tr}{tr}
\DeclareMathOperator{\htg}{ht}
\makeatletter
\@namedef{subjclassname@2020}{
  \textup{2020} Mathematics Subject Classification}
\makeatother
\title[Fourier coefficients of Siegel cusp forms]{An unconditional $5/12$ saving for Fourier coefficients of Siegel cusp forms of degree two}
\author{Haowu Wang}
\address{School of Mathematics and Statistics, Wuhan University, Wuhan 430072, Hubei, China}
\email{haowu.wangmath@whu.edu.cn}
\author{Shaoyun Yi}
\address{School of Mathematical Sciences, Xiamen University, Xiamen, Fujian 361005, China}
\email{yishaoyun926@xmu.edu.cn}
\hypersetup{pdftitle={An unconditional 5/12 saving for Fourier coefficients of Siegel cusp forms of degree two},pdfauthor={Haowu Wang and Shaoyun Yi}}
\begin{document}

\begin{abstract}
Let $F$ be a Siegel cusp form of integral weight $k$ for $\mathrm{Sp}_4(\mathbb{Z})$. For every positive definite half-integral matrix $T$ of order two, we prove that $a_F(T) \ll_{F,\varepsilon} \mu(T)^{1/6} (\det T)^{(k-1)/2+\varepsilon}$, where $\mu(T)$ is the minimum of the associated binary quadratic form. This improves Kohnen's 1992 uniform determinant saving from $13/36$ to $5/12$ for arbitrary content and discriminant. To obtain this saving, we establish the estimate $\lVert \phi_m \rVert^2 \ll_F m^{k-2/3} \sigma_0(m)^3$ for the Petersson norm of the $m$th Fourier--Jacobi coefficient, where $\sigma_0(m)$ is the number of divisors of $m$. Our approach is to average over neighborhoods of torsion points on elliptic curves and to use Hecke operators to bound the total contribution of the points of each order.
\end{abstract}
\maketitle

\section{Introduction}

Let $F$ be a scalar-valued Siegel cusp form of integral weight $k$ for $\Sp_4(\Z)$, with Fourier expansion
\[
 F(Z)=\sum_{T>0}a_F(T)\,\e(\tr(TZ)),\qquad Z\in\Hh_2,\qquad \e(x)=\exp(2\pi\ii x).
\]
Here $T$ runs over the positive definite symmetric half-integral matrices of order two.
Write
\[
 T=\left(\begin{smallmatrix}n&r/2\\r/2&m\end{smallmatrix}\right),\qquad
 \mu(T)=\min_{(a,b)\in\Z^2\setminus\{(0,0)\}}(na^2+rab+mb^2).
\]
Kohnen's papers of 1992--93 \cite{Koh92,Koh93b} gave
\begin{equation}\label{eq:kohnen-intro}
 a_F(T)\ll_{F,\eps}\mu(T)^{5/18}(\det T)^{(k-1)/2+\eps}
       \ll_{F,\eps}(\det T)^{k/2-13/36+\eps},
\end{equation}
where the second inequality follows from $\mu(T)\ll(\det T)^{1/2}$.
We improve \eqref{eq:kohnen-intro} for both parities of $k$ and for arbitrary content and discriminant by estimating individual Fourier--Jacobi coefficients in Petersson norm.

\begin{theorem}\label{thm:fourier}
For every $F$ as above, every $T>0$ and every $\eps>0$,
\begin{equation}\label{eq:fourier-main}
 a_F(T)\ll_{F,\eps}\mu(T)^{1/6}(\det T)^{(k-1)/2+\eps}
          \ll_{F,\eps}(\det T)^{k/2-5/12+\eps}.
\end{equation}
\end{theorem}

Relative to Hecke's bound $a_F(T)\ll_F(\det T)^{k/2}$, we say that a bound of the form $a_F(T)\ll_{F,\eps}(\det T)^{k/2-\delta+\eps}$ has determinant saving $\delta$.
Table~\ref{tab:fourier-bounds} compares bounds for scalar-valued Siegel cusp forms of integral weight $k$ for $\Sp_4(\Z)$.
Write $c(T)=\gcd(n,r,m)$ for the content of $T$, and call $T$ fundamental if $-4\det T$ is a fundamental discriminant.

The Lean formalizations accompanying \cite{Alpoge26,OpenAIERH26}
include Dirichlet GRH, which implies the quadratic Dirichlet
Lindel\"of bound assumed in \cite[Theorem~2]{Koh22}.
Dirichlet GRH and ERH for Dedekind zeta functions do not cover the
degree-eight Rankin--Selberg $L$-functions in
\cite[Corollary~3.7 and Remark~3.8]{CMS25}.
Under GRH for these $L$-functions, Hecke decomposition gives
$\delta=1/2$ for all $F$ and $T>0$ by
\cite[Corollary~1.2]{CMS25} and \cite[Theorem~1.2.2]{PS23}.

Subsequent to the first version of this paper, proofs of the
Grand Riemann Hypothesis for automorphic $L$-functions over number
fields were announced in the anonymous project \cite{AnonymousGLn26}
and in OpenAI's preprint \cite{OpenAIGRH26}.
Our proof of Theorem~\ref{thm:fourier} does not use GRH.

\begin{table}[ht]
\centering
\footnotesize
\setlength{\tabcolsep}{4pt}
\renewcommand{\arraystretch}{1.2}
\setlength{\captionindent}{1pc}
\caption{Determinant savings for Siegel Fourier coefficients of degree two.}
\label{tab:fourier-bounds}
\begin{tabular}{@{}>{\raggedright\arraybackslash}p{42mm}c>{\raggedright\arraybackslash}p{91mm}@{}}
\toprule
Result & Saving $\delta$ & Range and hypotheses\\
\midrule
Kitaoka \cite{Kit84} & $1/4$ & All $T>0$, even $k\ge6$.\\
Kohnen \cite{Koh92,Koh93b} & $13/36$ & All $T>0$, with the refinement \eqref{eq:kohnen-intro}.\\
\textbf{Theorem~\ref{thm:fourier}} & $\mathbf{5/12}$ & \textbf{All $T>0$}, with the refinement \eqref{eq:fourier-main}.\\ \hline
Kohnen \cite[Thm.~1]{Koh22} & $31/72$ & Even $k$, at least one class in each genus of primitive forms.\\ \hline
Assing \cite[Thm.~1.1]{Ass25} & $\frac{19}{45}+\frac{355\eta}{1008}$ &
Fundamental $T$, even $k$, $\mu(T)\le(\det T)^{7/25-\eta}$ for fixed $\eta>0$.\\ \hline
Kohnen \cite[p.~134, (15)]{Koh93c}, Paul--Saha \cite[Thm.~1.2.2]{PS23}
 & $1/2$ & All $T>0$, with $F$ in the Saito--Kurokawa subspace.\\ \hline
Kohnen \cite[Thm.~2]{Koh22}, \cite{Alpoge26,OpenAIERH26} & $1/2$ & Even $k$, at least one class in each genus of primitive forms.\\ \hline
Comtat et al.\ \cite[Cor.~1.2]{CMS25} & $1/2$ & All $T>0$ for non-lift eigenforms under the relevant automorphic GRH, with a further factor $c(T)^{-1/2}$.\\ \hline
Hecke decomposition \cite{CMS25,PS23} & $1/2$ & All $T>0$ for an arbitrary fixed $F$, assuming the preceding GRH for each of its non-lift Hecke components.\\ \hline
J\"a\"asaari et al.\ \cite[Thm.~C]{JLS23} & $1/2$ &
For fundamental $T$ and even $k>2$,
$|a_F(T)|\ll_{F,\eps}(\det T)^{(k-1)/2}(\log(4\det T))^{-1/8+\eps}$
under the GRH assumptions of \cite[Thm.~5.14(i)]{JLS23}.
At full level, \mbox{\cite[Thm.~5.14(ii)]{JLS23}} follows from
\cite[Thm.~1.4]{FM24}.\\ \hline
Resnikoff--Salda\~na \cite[Conj.~IV]{RS74}, \cite[\S1.2]{PS23} & $3/4$ &
Conjectural in its modern form \cite[p.~134, Conj.~1]{Koh93c} for all~$T>0$, with $F$ orthogonal to the Saito--Kurokawa subspace.\\
\bottomrule
\end{tabular}
\end{table}

Under the refined Gan--Gross--Prasad conjecture for Fourier--Jacobi
periods and the relevant GRH, Paul, Pitale, Saha and Schmidt
\cite[Proposition~3.10]{PPSS26} obtain
$a_F(T)\ll_{F,\eps}m^{1/2+\eps}(\det T)^{k/2-3/4+\eps}$
for even-weight Hecke eigenforms in the orthogonal complement of the
Saito--Kurokawa subspace when the lower right entry $m$ is $1$ or an odd
prime. It would be interesting to know whether the automorphic GRH
assumed in \cite[Corollary~1.2]{CMS25} alone implies a uniform saving
$\delta>1/2$ on this orthogonal complement.  

\subsection{Reduction to a Petersson norm}
Assume $F\ne0$ and write
\begin{equation}\label{e_FJ_expansion}
 F\!\left(\begin{smallmatrix}\tau&z\\z&\tau'\end{smallmatrix}\right)
   =\sum_{m\ge1}\phi_m(\tau,z)\,\e(m\tau'),\qquad
 \phi_m(\tau,z)=\sum_{4mn>r^2}c_m(n,r)\,\e(n\tau+rz),
\end{equation}
where $\phi_m\in J_{k,m}^{\mathrm{cusp}}$ and $a_F(T)=c_m(n,r)$.
For $U\in\GL_2(\Z)$ we have $a_F(U^{\mathrm T}TU)=(\det U)^k a_F(T)$.
Since $\mu(T)$ and $\det T$ are invariant under this change of basis,
we may work with a reduced representative and assume that
\begin{equation}\label{e_reduced_index}
 |r|\le m=\mu(T)\le n,\qquad D=4\det T=4mn-r^2\ge4m^2-m^2=3m^2.
\end{equation}
Let $\cF_1$ be the standard fundamental domain for $\SL_2(\Z)$, with $d\mu(\tau)=dx\,dy/y^2$ for $\tau=x+\ii y$.
On the elliptic torus $E_\tau=\C/(\Z\tau+\Z)$ take $d\nu_\tau(z)=d\Re z\,d\Im z/y$, the probability area measure.
For $z=\alpha\tau+\beta$ this is $d\alpha\,d\beta$.
For $\gamma=\left(\begin{smallmatrix}a&b\\c&d\end{smallmatrix}\right)\in\SL_2(\Z)$
write $\gamma.\tau=(a\tau+b)/(c\tau+d)$.
The translation and modular transformation laws for $\phi_m$ are
\begin{align}
 \phi_m(\tau,z+\lambda\tau+\mu)
 &=\e\big(-m(\lambda^2\tau+2\lambda z)\big)\phi_m(\tau,z)
 \quad(\lambda,\mu\in\Z),
 \label{e_Jacobi_translation_law}\\
 \phi_m\!\left(\gamma.\tau,\frac{z}{c\tau+d}\right)
 &=(c\tau+d)^k\,\e\!\left(\frac{mc z^2}{c\tau+d}\right)\phi_m(\tau,z).
 \label{e_Jacobi_modular_law}
\end{align}
Put
\begin{equation}\label{e_Big_Phi}
 \Phi_m(\tau,z)=y^{k/2}e^{-2\pi m(\Im z)^2/y}|\phi_m(\tau,z)|.
\end{equation}
It follows from \eqref{e_Jacobi_translation_law} and
\eqref{e_Jacobi_modular_law} that
\begin{align}
 \Phi_m(\tau,z+\lambda\tau+\mu)&=\Phi_m(\tau,z),
 \label{e_Phi_translation}\\
 \Phi_m\!\left(\gamma.\tau,\frac{z}{c\tau+d}\right)&=\Phi_m(\tau,z).
 \label{e_Phi_invariance}
\end{align}
In particular, $\Phi_m(\tau,\cdot)$ is a function on $E_\tau$,
and the Petersson norm is
\begin{equation}\label{eq:jacobi-norm}
 \|\phi_m\|^2=\int_{\cF_1}\int_{E_\tau}
             \Phi_m(\tau,z)^2\,d\nu_\tau(z)\,d\mu(\tau).
\end{equation}

Kohnen's inequality for Jacobi cusp forms \cite[p.~172, Proposition]{Koh92} applies since $k\ge10$ whenever $F\ne0$ \cite[Theorem~3]{Igu64}.
Our norm \eqref{eq:jacobi-norm} integrates over the full torus $E_\tau$.
Kohnen's squared norm is half of ours, since $-I_2$ identifies $z$ with $-z$ on the Jacobi quotient.
Absorbing the resulting constant, Kohnen's inequality gives
\begin{equation}\label{eq:kohnen-coeff}
 a_F(T)\ll_{k,\eps}D^{k/2-3/4}(m+D^{1/2+\eps})^{1/2}\,
 m^{(1-k)/2}\|\phi_m\|
 \ll_{k,\eps}D^{(k-1)/2+\eps}\bigl(m^{1-k}\|\phi_m\|^2\bigr)^{1/2},
\end{equation}
where the last step uses $m\le\sqrt{D/3}$ from \eqref{e_reduced_index}.
The dependence on the minimum therefore comes from the square root of the normalized squared norm $m^{1-k}\|\phi_m\|^2$.

Kohnen \cite[Theorem~2]{Koh93b} applied Landau's method to the Dirichlet series of Jacobi Petersson products introduced by Kohnen and Skoruppa \cite{KS89}.
Differencing partial sums and applying M\"obius inversion, he obtained
$m^{1-k}\|\phi_m\|^2\ll_{F,\eps}m^{5/9+\eps}$. This gives the factor $\mu(T)^{5/18}$ in \eqref{eq:kohnen-intro}.
We shall prove directly, for each $m\ge1$, that
\begin{equation}\label{eq:norm-main}
 m^{1-k}\|\phi_m\|^2\ll_F m^{1/3}\sigma_0(m)^3,
 \qquad \sigma_0(m)=\sum_{j\mid m}1.
\end{equation}
Taking square roots in \eqref{eq:norm-main} and using $\sigma_0(m)\ll_\eps m^\eps$ in \eqref{eq:kohnen-coeff} gives the factor $m^{1/6}$ in Theorem~\ref{thm:fourier}.
The determinant bound then follows from \eqref{e_reduced_index}.
The conjecture $m^{1-k}\|\phi_m\|^2\ll_{F,\eps}m^\eps$ \cite[\S4, Conjecture~2]{Koh93c} would give $\delta=1/2$.
Kohnen and Sengupta \cite[Theorem~2]{KS17} proved this conjecture
for Hecke eigenforms of even weight in the Saito--Kurokawa subspace.
For general $F$, they proved the mean bound
$\sum_{m\le X}\|\phi_m\|^2\ll_F X^k$ \cite[Theorem~1]{KS17}.

\subsection{Notation}\label{sec:notation}

For each positive integer $q$, put
\begin{equation}\label{e_congruence_subgroups}
 \begin{aligned}
 \Gamma(q)&=\left\{\gamma\in\SL_2(\Z):
 \gamma\equiv\left(\begin{smallmatrix}1&0\\0&1\end{smallmatrix}\right)\pmod q\right\},\\
 \Gamma_1(q)&=\left\{\gamma\in\SL_2(\Z):
 \gamma\equiv\left(\begin{smallmatrix}1&*\\0&1\end{smallmatrix}\right)\pmod q\right\},\\
 \Gamma_0(q)&=\left\{\gamma\in\SL_2(\Z):
 \gamma\equiv\left(\begin{smallmatrix}*&*\\0&*\end{smallmatrix}\right)\pmod q\right\}.
 \end{aligned}
\end{equation}
We equip $X_q=\Gamma(q)\backslash\SL_2(\R)$ with probability Haar measure.
For positive integers $m$ and $q$, write $N=\gcd(m,q)$ and $u=m/N$.
For $x,\theta\in\R$ and $y>0$, write
\begin{equation}\label{e_Iwasawa_decomp_components}
 n(x)=\left(\begin{smallmatrix}1&x\\0&1\end{smallmatrix}\right),\quad
 a(y)=\left(\begin{smallmatrix}\sqrt y&0\\0&1/\sqrt y\end{smallmatrix}\right),\quad
 \kappa_\theta=\left(\begin{smallmatrix}
 \cos\theta&\sin\theta\\-\sin\theta&\cos\theta
 \end{smallmatrix}\right).
\end{equation}
For $g\in\SL_2(\R)$ we use the Iwasawa decomposition and the height function
\begin{equation}\label{eq:height-and-iwasawa}
 g=n(x)a(y)\kappa_\theta,\qquad
 \htg(g)=\max_{\gamma\in\SL_2(\Z)}\Im\big((\gamma g).\ii\big).
\end{equation}
Write $\A,\A_{\text{fin}}$ for the adeles and finite adeles of $\Q$ and
put $\widehat{\Z}=\prod_p\Z_p$. Let $G=\GL_2$ over $\Q$, with
$G(A)=\GL_2(A)$ for any commutative ring $A$. Write $I=I_2$
for the $2\times2$ identity matrix.

\subsection{Outline of the proof}\label{sec:outline}

Kohnen recovers individual Petersson norms from a Dirichlet series
involving all the Fourier--Jacobi coefficients. We keep $m$ fixed.

\smallskip
\noindent\textit{Step 1. A weighted covering.}
Motivated by the torsion values in \cite[\S3]{LW26}, we cover
$E_\tau$ by disks about torsion points. For a center of order $q$
and a circle of radius $R\sqrt{yh}$, with $1/m\le h\le2/m$, put
\[
 t=q\sqrt{1+R^2},\qquad \omega(x)=\frac{m}{m+x^3}\quad(x\ge0).
\]
The covering multiplicity allows us to weight each circle by
$\omega(t)$. Proposition~\ref{prop:cover} gives
\[
 m^{1-k}\|\phi_m\|^2
 \ll_k\sum_{q\ge1}\int_0^\infty\omega(t)C_{m,q}(R)R\,dR,
\]
where $C_{m,q}(R)$ in \eqref{eq:circle} collects the weighted circle averages of
$\Phi_m^2$ about the points of exact order $q$.

\smallskip
\noindent\textit{Step 2. Transferring the Fourier coefficient.}
For each point on a circle centered at $z_0$, \eqref{eq:torsion-period}
gives $g_1\in X_q$ such that the integrand in $C_{m,q}(R)$ satisfies
\[
 h^k e^{-4\pi mh}\Phi_m(\tau,z_0+Re^{\ii\theta}\sqrt{yh})^2
 =|\mathcal{A}_{m}V_{q,R}(g_1,v)|^2,\qquad v=th.
\]
Here $V_{q,R}$ is the normalized restriction of a translate of $F$
to $X_q\times X_q$ defined in \eqref{e_Siegel_restriction},
and $\mathcal{A}_{m}$ extracts its $m$th Fourier coefficient in the
second variable over a period of length $q$, as in
\eqref{eq:elliptic-functional}.

The height $v\in[t/m,2t/m]$ can be as small as $1/m$.
To raise it to at least one while controlling the $L^2$-norm,
we use the finite Hecke operators of Lemma~\ref{lem:transfer}.
For each $H>0$ they give a function $W$ such that
\[
 \mathcal{A}_{m}V_{q,R}(g_1,v)=u^{-1/2}\mathcal{A}_{N}W(g_1,uv),
 \qquad \|W\|_{2,H}\le\sigma_0(u)\|V_{q,R}\|_{2,H},
\]
where the norm $\|\cdot\|_{2,H}$ defined in \eqref{eq:truncated-norm}
is restricted to $\htg(g_1)\ge H$ in the first variable.
For $p^e\Vert u$, $e\ge1$, let $T_p$ be as in \eqref{eq:Tp}.
When $p\mid q$, i.e., in the possibly ramified case, the level
condition does not guarantee $G(\Z_p)$-invariance.
On each spectral component of the adelic extension of $V_{q,R}$,
\eqref{eq:unitary-projection} lets us move an $\SL_2(\Z_p)$-translation
from the second variable to the first, where it acts unitarily.
By \eqref{eq:conjugation-invariance}, conjugating $T_p^*T_p$ by
$\SL_2(\Z_p)$ leaves the value of its quadratic form on this vector
unchanged. We therefore average over these conjugates as in
\eqref{eq:averaged-factors}.
On tempered representations the average has norm at most $(e+1)^2$
by \eqref{eq:averaged-bound}. Taking square roots in
\eqref{eq:common-prime-bound} gives the same factor $e+1$ as in
the spherical case \eqref{eq:spherical-bound}.

The new height $uv$ lies in $[t/N,2t/N]$, with $t/N\ge1$.
By \eqref{eq:invar} and the rotation symmetry,
$\|W(\cdot,g)\|_H^2$ defined in \eqref{eq:truncated-norm}
descends to $\Gamma_0(N)\backslash\Hh$.
At these heights the strip $\mathcal S_{N,t}$ in
\eqref{eq:strip-region} embeds in this quotient.
Cauchy--Schwarz and comparison with hyperbolic area give
\eqref{eq:strip-bound},
\[
 \int_{t/m}^{2t/m}\|\mathcal{A}_{m}V_{q,R}(\cdot,v)\|_H^2\,\frac{dv}{v}
 \ll\frac{t}{m}[\SL_2(\Z):\Gamma_0(N)]\,\|W\|_{2,H}^2.
\]

\smallskip
\noindent\textit{Step 3. The exponent $1/3$.}
By \eqref{eq:height-cutoff}, the covering allows us to take
$H=t^3/(7^4m)$. The region $\htg(g_1)\ge H$ has measure
$\ll\min(1,H^{-1})\ll\omega(t)$, giving the second weight in
Proposition~\ref{prop:torsion}.
In \eqref{eq:radial-integral} the change of variables
$t=q\sqrt{1+R^2}$ absorbs the factor $q^2$ from the torsion points.
We obtain
\[
 \frac{q^2}{m}\int_0^\infty t\,\omega(t)^2R\,dR
 =\frac{\omega(q)}3.
\]
Grouping $q$ by $N=\gcd(m,q)$ and using
$\sum_{j\ge1}\omega(Nj)\ll m^{1/3}/N$
gives the bound in \eqref{eq:divisor-sum}
\[
 m^{1-k}\|\phi_m\|^2\ll_F m^{1/3}
 \sum_{N\mid m}\frac{[\SL_2(\Z):\Gamma_0(N)]}{N}\,
 \sigma_0(m/N)^2.
\]
By \eqref{eq:divisor-bound}, the divisor sum is at most
$\sigma_0(m)^3$, which proves \eqref{eq:norm-main}.

\section{The Petersson norm of a Fourier--Jacobi coefficient}\label{sec:recovery}

We estimate \eqref{eq:jacobi-norm} by covering each $E_\tau$ with disks about torsion points and integrating in polar coordinates about their centers.
The covering estimate is uniform in $\tau\in\cF_1$.

\subsection{A covering of the elliptic torus}
Fix $m\ge1$ and $\tau\in\cF_1$. Write $y=\Im\tau$ and $\Lambda_\tau=\Z\tau+\Z$.
A torsion point of exact order $q$ in $E_\tau$ is represented by
$(a\tau+b)/q$ with $a,b\in\Z$ and $\gcd(a,b,q)=1$.
Its lifts to $\C$ are the points
\[
 \frac{a\tau+b}{q}+\lambda,\qquad \lambda\in\Lambda_\tau.
\]
We count distinct lifts of the same torsion point separately.
For each such lift $z_0$, the order of $z_0+\Lambda_\tau$ in $E_\tau$
is the least positive integer $q$ such that $qz_0\in\Lambda_\tau$.

Fix $h\in[1/m,2/m]$ and measure the distance to a lift in units of $\sqrt{yh}$.
For $z\in\C$ and a lift $z_0$, write
\begin{equation}\label{eq:disk-coordinates}
 z-z_0=Re^{\ii\theta}\sqrt{yh},\qquad
 t=q\sqrt{1+R^2}.
\end{equation}
Here $R\ge0$, and $\theta$ may be chosen arbitrarily if $R=0$.
For the covering argument we put
\begin{equation}\label{eq:cutoff-weight}
 Q=\max\{m^{1/3},(my)^{1/4}\},\qquad
 \omega(x)=\frac{m}{m+x^3}\quad(x\ge0).
\end{equation}

\begin{lemma}\label{lem:cover}
For each $h\in[1/m,2/m]$, the closed disks
\begin{equation}\label{eq:disk-cover}
 |z-z_0|\le\sqrt{yh}\sqrt{(7Q/q)^2-1},
 \qquad \operatorname{ord}(z_0+\Lambda_\tau)=q\le7Q,
\end{equation}
cover $\C$ with multiplicity at least $Q^3/m$.
Consequently, for every $z\in\C$,
\begin{equation}\label{eq:weight-cover}
 \sum_{z_0:\,t\le7Q}\omega(t)\gg1 .
\end{equation}
\end{lemma}

\begin{proof}
By \eqref{eq:disk-coordinates}, the condition \eqref{eq:disk-cover}
is equivalent to $t\le7Q$.
Write $z=\alpha\tau+\beta$ with $\alpha,\beta\in\R$ and put $L=Q\sqrt{y/m}$.
Partition $[0,1)^2$ into $\lceil y/L\rceil\lceil 1/L\rceil$
rectangles with side lengths at most $L/y$ and $L$, respectively.
The two terms in the definition of $Q$ in \eqref{eq:cutoff-weight} give
\[
 \frac{y}{L^2}=\frac{m}{Q^2}\le Q,\qquad
 \frac{y}{L}=\frac{\sqrt{my}}{Q}\le Q.
\]
Since $y\ge\sqrt3/2$, we also have $1/L=(1/y)(y/L)\le 2Q$.
Hence, as $Q\ge1$, the number of rectangles is at most
\begin{equation}\label{eq:rectangle-count}
 \left\lceil\frac{y}{L}\right\rceil
 \left\lceil\frac{1}{L}\right\rceil
 \le \frac{y}{L^2}+\frac{y}{L}+\frac{1}{L}+1
 \le 5Q.
\end{equation}

We first approximate a multiple of $z$ by a lattice point.
By \eqref{eq:rectangle-count} and the pigeonhole principle, two of the
$\lfloor5Q\rfloor+1$ pairs
\[
 \big(\{i\alpha\},\{i\beta\}\big),\qquad 0\le i\le\lfloor5Q\rfloor,
\]
with distinct indices lie in the same rectangle.
Subtracting the pair with smaller index gives integers $j,a,b$ with
\begin{equation}\label{eq:simultaneous-approximation}
 1\le j\le5Q,\qquad |j\alpha-a|\le L/y,\qquad |j\beta-b|\le L.
\end{equation}
Since $|\tau|\le2y/\sqrt3$, it follows that
\begin{equation}\label{eq:lattice-approximation}
 |jz-(a\tau+b)|
 \le |\tau|\,|j\alpha-a|+|j\beta-b|
 \le (|\tau|/y+1)L\le3L.
\end{equation}

To obtain the required multiplicity, we vary the integer $b$.
By \eqref{eq:cutoff-weight}, if $Q=m^{1/3}$ then $y\le m^{1/3}$ and
$L\le1$, while if $Q=(my)^{1/4}$ then $L=Q^3/m\ge1$.
Thus the points
\begin{equation}\label{eq:horizontal-lifts}
 z_0=\frac{a\tau+b'}{j},\qquad b'\in\Z,\quad |b'-b|\le L,
\end{equation}
give $2\lfloor L\rfloor+1\ge\max\{1,L\}=Q^3/m$ distinct lifts.
Since $jz_0\in\Lambda_\tau$, the order $q$ of
$z_0+\Lambda_\tau$ divides $j$.
Hence $q\le j$ and, by \eqref{eq:lattice-approximation}
and \eqref{eq:horizontal-lifts},
\begin{equation}\label{eq:lift-distance}
 j|z-z_0|\le |jz-(a\tau+b)|+|b'-b|\le4L,\qquad
 qR\le jR=\frac{j|z-z_0|}{\sqrt{yh}}\le\frac{4L}{\sqrt{yh}}\le4Q.
\end{equation}
Using $q\le j$ and $j\le5Q$ from \eqref{eq:simultaneous-approximation}, we get
$t^2=q^2+(qR)^2\le(25+16)Q^2<49Q^2$.
Since $\omega$ is decreasing and $Q^3\ge m$, summing over these lifts gives
\[
 \sum_{z_0:\,t\le7Q}\omega(t)
 \ge\frac{Q^3}{m}\omega(7Q)
 =\frac{Q^3}{m+343Q^3}\ge\frac1{344},
\]
which proves \eqref{eq:weight-cover}.
\end{proof}

The weighted covering \eqref{eq:weight-cover} leads to the following
bound in terms of circle averages.

\begin{proposition}\label{prop:cover}
For every $m\ge1$ we have
\begin{equation}\label{eq:weighted-norm}
 m^{1-k}\|\phi_m\|^2\ll_k
 \sum_{q\ge1}\int_0^\infty \omega(t) C_{m,q}(R)R\,dR,
\end{equation}
where $t=q\sqrt{1+R^2}$, $Q$ is given by \eqref{eq:cutoff-weight}
with $y=\Im\tau$, and
\begin{equation}\label{eq:circle}
 C_{m,q}(R)=
 \int_{\substack{\tau\in\cF_1\\ t\le7Q}}
 \sum_{\operatorname{ord}(z_0)=q}
 \int_0^{2\pi}\!\!\int_{1/m}^{2/m}
 h^k e^{-4\pi mh}\Phi_m(\tau,z_0+Re^{\ii\theta}\sqrt{yh})^2
 \,\frac{dh}{h}\,\frac{d\theta}{2\pi}\,d\mu(\tau).
\end{equation}
In \eqref{eq:circle} each point of order $q$ in $E_\tau$ is counted once, whereas Lemma~\ref{lem:cover} counts all its lifts.
\end{proposition}

\begin{proof}
First, the substitution $s=mh$ in the integral of the $h$-weight
in \eqref{eq:circle} gives
\begin{equation}\label{e_substitution}
 \int_{1/m}^{2/m}h^k e^{-4\pi mh}\,\frac{dh}{h}
 =m^{-k}\int_1^2 s^{k-1}e^{-4\pi s}\,ds\asymp_k m^{-k}.
\end{equation}
By \eqref{eq:jacobi-norm} and \eqref{e_substitution}, we see that
\begin{equation}\label{eq:norm-main_1}
 m^{1-k}\|\phi_m\|^2
 \asymp_k m\int_{\cF_1}\int_{E_\tau}\int_{1/m}^{2/m}
 \big(h^{k/2}e^{-2\pi mh}\Phi_m(\tau,z)\big)^2
 \,\frac{dh}{h}\,d\nu_\tau(z)\,d\mu(\tau).
\end{equation}
Take $P_\tau=\{\alpha\tau+\beta:0\le\alpha,\beta<1\}$ as a
fundamental parallelogram for $\Lambda_\tau$ and let $dA$ denote plane area.
Since $P_\tau$ has area $y$, we have $dA(z)/y=d\nu_\tau(z)$ upon
identifying $E_\tau$ with $P_\tau$ up to a set of measure zero.
Interchanging the order of integration in \eqref{eq:norm-main_1}
and applying \eqref{eq:weight-cover} for each $z,h$, we obtain
\begin{equation}\label{eq:covered-norm}
 m^{1-k}\|\phi_m\|^2
 \ll_k m\int_{\cF_1}\int_{1/m}^{2/m} h^k e^{-4\pi mh}
 \int_{P_\tau}\sum_{z_0:\,t\le7Q}\omega(t)\Phi_m(\tau,z)^2
 \,\frac{dA(z)}{y}\,\frac{dh}{h}\,d\mu(\tau).
\end{equation}

Group the lifts in \eqref{eq:covered-norm} by their images in $E_\tau$.
Fix $\tau,h$ and a representative $z_0$ of a point of order $q$.
Put $t(w)=q\sqrt{1+|w|^2/(yh)}$.
The translates $P_\tau-z_0-\lambda$, $\lambda\in\Lambda_\tau$, tile $\C$ up to their boundaries.
By \eqref{e_Phi_translation} and the substitution $w=z-z_0-\lambda$,
the contribution of this point to the innermost integral in
\eqref{eq:covered-norm} is
\begin{equation}\label{eq:lattice-unfolding}
 \sum_{\lambda}
 \int_{\substack{w\in P_\tau-z_0-\lambda\\t(w)\le7Q}}
 \omega(t(w))\Phi_m(\tau,z_0+w)^2\,\tfrac{dA(w)}{y}
 =\int_{t(w)\le7Q}
 \omega(t(w))\Phi_m(\tau,z_0+w)^2\,\tfrac{dA(w)}{y}.
\end{equation}
In the polar coordinates \eqref{eq:disk-coordinates}, we have
$m\,dA(w)/y=mhR\,dR\,d\theta\le2R\,dR\,d\theta$.
Thus $m$ times the integral on the right of \eqref{eq:lattice-unfolding}
is bounded by
\[
 4\pi\int_{\substack{R\ge0\\ t\le7Q}}\omega(t)
 \int_0^{2\pi}\Phi_m(\tau,z_0+Re^{\ii\theta}\sqrt{yh})^2
 \,\frac{d\theta}{2\pi}\,R\,dR.
\]
Since $t=q\sqrt{1+R^2}$ is now independent of $h,\theta$,
we may integrate first in $h,\theta$ and $\tau$ by Tonelli's theorem.
In view of \eqref{eq:circle}, summing over the torsion points in
\eqref{eq:covered-norm} gives \eqref{eq:weighted-norm} as desired.
\end{proof}

\subsection{Unfolding the torsion points}\label{sec:angular}
We express the integrand in \eqref{eq:circle} in terms of a single Fourier
coefficient in the second elliptic variable.
We embed $\SL_2(\R)\times\SL_2(\R)$ in $\Sp_4(\R)$ by letting the
two factors act on the two symplectic planes. For
$M=\left(\begin{smallmatrix}A&B\\C&D\end{smallmatrix}\right)\in\Sp_4(\R)$
and $Z\in\Hh_2$, we have
\begin{equation}\label{eq:symplectic-action}
 (F|_k M)(Z)=\det(CZ+D)^{-k}F(M.Z),\qquad M.Z=(AZ+B)(CZ+D)^{-1}.
\end{equation}
Let $S=\left(\begin{smallmatrix}0&1\\1&0\end{smallmatrix}\right)$,
and let $F_q$ be the translate of $F$ by
$q^{-1/2}\left(\begin{smallmatrix}I&S\\0&qI\end{smallmatrix}\right)\in\Sp_4(\R)$.
Thus
\begin{equation}\label{e_Fq}
 F_q(Z)=q^{-k}F((Z+S)/q).
\end{equation}
Set
\begin{equation}\label{e_Siegel_restriction}
 \rho=\sqrt{1+R^2},\quad
 Z_R=\frac{\ii I+RS}{\rho}
 =\frac1\rho\left(\begin{smallmatrix}\ii&R\\R&\ii\end{smallmatrix}\right),\quad
 V_{q,R}(g_1,g_2)=\rho^{-k}\big(F_q|_k(g_1,g_2)\big)(Z_R).
\end{equation}
The normalization of $Z_R$ is chosen so that
$(\kappa_\theta,\kappa_{-\theta}).Z_R=Z_R$ for $\theta\in\R$.

\begin{lemma}\label{lem:restriction}
Uniformly for $q\ge1$ and $R\ge0$, we have
\begin{equation}\label{e_VR_infty_norm}
 \|V_{q,R}\|_\infty=\sup_{g_1,g_2\in\SL_2(\R)}|V_{q,R}(g_1,g_2)|\ll_F1.
\end{equation}
Moreover,
\begin{align}
 V_{q,R}(\gamma_1 g_1,\gamma_2 g_2)&=V_{q,R}(g_1,g_2)
 \quad\text{if }\gamma_1,\gamma_2\in\SL_2(\Z),\quad
 \gamma_2\equiv S\gamma_1S\pmod q, \label{eq:graph-invariance}\\
 V_{q,R}(g_1 \kappa_\theta,g_2 \kappa_{-\theta})&=V_{q,R}(g_1,g_2).
 \label{eq:rotation}
\end{align}
For each $g_1$, the function $V_{q,R}(g_1,\cdot)$ is cuspidal.
Every irreducible constituent of the closed span of its right
$\SL_2(\R)$-translates in $L^2(X_q)$ is a holomorphic discrete
series of lowest weight $k_0\ge k$.
\end{lemma}

\begin{proof}
We have $\|V_{q,R}\|_\infty\le\sup_{Z\in\Hh_2}(\det\Im Z)^{k/2}|F(Z)|\ll_F1$,
since $F_q$ is a symplectic translate of $F$ and $\det\Im Z_R=\rho^{-2}$.
On conjugating the embedded pair $\gamma_i=\left(\begin{smallmatrix}a_i&b_i\\c_i&d_i\end{smallmatrix}\right)$ by $\left(\begin{smallmatrix}I&S\\0&qI\end{smallmatrix}\right)$, the only possible denominators occur in the block
\[
 q^{-1}\left(\begin{smallmatrix}b_1-c_2&\quad d_2-a_1\\d_1-a_2&\quad b_2-c_1\end{smallmatrix}\right).
\]
This gives \eqref{eq:graph-invariance}.
For $J=\operatorname{diag}(1,-1)$ we have $Z_R J Z_R=-J$ and $\tr(JZ_R)=0$.
Consequently
\[
 (\cos\theta)Z_R+(\sin\theta)J
   = Z_R\big((\cos\theta)I-(\sin\theta)JZ_R\big),\qquad
 \det\big((\cos\theta)I-(\sin\theta)JZ_R\big)=1,
\]
which proves \eqref{eq:rotation}.

To prove cuspidality, write
$Z=\left(\begin{smallmatrix}\tau&z\\z&\tau'\end{smallmatrix}\right)$ with $\tau'\in\Hh$.
By \eqref{eq:symplectic-action}, \eqref{e_Fq} and \eqref{e_FJ_expansion},
\begin{equation}\label{eq:unipotent-expansion}
 (F_q|_k(I,n(x)))(Z)
 =F_q\!\left(\begin{smallmatrix}\tau&z\\z&\tau'+x\end{smallmatrix}\right)
 =q^{-k}\sum_{j\ge1}\phi_j\!\left(\frac{\tau}{q},\frac{z+1}{q}\right)
   \e(j\tau'/q)\,\e(jx/q).
\end{equation}
Applying $|_k(g_1,g_2)$ and evaluating at $Z_R$ shows that
$V_{q,R}(g_1,n(x)g_2)$ has zero constant term in $x$.
Moreover, for every $\gamma\in\SL_2(\Z)$,
\eqref{eq:graph-invariance} gives
\begin{equation}\label{eq:classical-constant-term}
 \frac1q\int_0^q V_{q,R}(g_1,\gamma n(x)\gamma^{-1}g_2)\,dx
 =\frac1q\int_0^q V_{q,R}(S\gamma^{-1}Sg_1,n(x)\gamma^{-1}g_2)\,dx=0.
\end{equation}
This proves cuspidality at every cusp $\gamma.\infty$.

To study the rotation weights, we use the Cayley transform
$B=(Z-\ii I)(Z+\ii I)^{-1}$ and the operator norm
\begin{equation}\label{eq:op-norm}
 \|B\|_{\mathrm{op}}
 =\sup_{v\in\C^2\setminus\{0\}}\frac{\|Bv\|_2}{\|v\|_2}.
\end{equation}
This transform identifies $\Hh_2$ with the symmetric matrices
$B$ of norm less than one, with inverse $Z=\ii(I+B)(I-B)^{-1}$.
In fact, both directions follow from
\begin{equation}\label{eq:cayley-identities}
 (Z+\ii I)^*(I-B^*B)(Z+\ii I)=4\Im Z,\quad
 (I-B)^*(\Im Z)(I-B)=I-B^*B.
\end{equation}

Set
\begin{equation}\label{eq:second-rotation}
 M_\theta=(I,\kappa_\theta)
 =\left(\begin{smallmatrix}
 D_\theta&-C_\theta\\C_\theta&D_\theta
 \end{smallmatrix}\right),
 \qquad C_\theta=\operatorname{diag}(0,-\sin\theta),\quad
 D_\theta=\operatorname{diag}(1,\cos\theta).
\end{equation}
Put $E_\theta=\operatorname{diag}(1,e^{\ii\theta})$.
Since $\ii C_\theta+D_\theta=E_\theta^{-1}$,
$\ii C_\theta-D_\theta=-E_\theta$ and $Z(I-B)=\ii(I+B)$, we obtain
\begin{equation}\label{eq:rotation-factor}
 (C_\theta Z+D_\theta)(I-B)=E_\theta^{-1}-E_\theta B
 =(I-E_\theta B E_\theta)E_\theta^{-1}.
\end{equation}
Taking determinants gives
\begin{equation}\label{eq:rotation-determinant}
 \det(C_\theta Z+D_\theta)=e^{-\ii\theta}
       \det(I-E_\theta B E_\theta)/\det(I-B).
\end{equation}
Write $Z'=M_\theta.Z=(D_\theta Z-C_\theta)(C_\theta Z+D_\theta)^{-1}$. Then
\begin{equation}\label{eq:rotation-cayley}
 (Z'\pm\ii I)(C_\theta Z+D_\theta)=(D_\theta\pm\ii C_\theta)(Z\pm\ii I),
\end{equation}
so the Cayley transform of $Z'$ is
\begin{equation}\label{eq:bounded-rotation}
 B'=(Z'-\ii I)(Z'+\ii I)^{-1}
   =(D_\theta-\ii C_\theta)B(D_\theta+\ii C_\theta)^{-1}
   =E_\theta B E_\theta.
\end{equation}
For a holomorphic function $f$ on $\Hh_2$, define
\begin{equation}\label{eq:cayley-function}
 \widetilde f(B)=\det(I-B)^{-k}f\big(\ii(I+B)(I-B)^{-1}\big).
\end{equation}
By \eqref{eq:symplectic-action}, \eqref{eq:rotation-determinant}
and \eqref{eq:bounded-rotation}, we have
\begin{equation}\label{eq:bounded-slash}
 \widetilde{f|_k M_\theta}(B)
 =\frac{f(Z')}{\det(I-B)^k\det(C_\theta Z+D_\theta)^k}
 =e^{\ii k\theta}\frac{f(Z')}{\det(I-B')^k}
 =e^{\ii k\theta}\widetilde f(E_\theta B E_\theta).
\end{equation}

We need the rotation weights of every right translate in the second
variable. Take $g_0=\left(\begin{smallmatrix}a&b\\c&d\end{smallmatrix}\right)
\in\SL_2(\R)$ and apply \eqref{eq:bounded-slash} with
$f=F_q|_k(g_1,g_2)$ and $Z=(I,g_0).Z_R$.
Since the lower right entry of $Z_R$ is $\ii/\rho$ by
\eqref{e_Siegel_restriction}, we obtain
\begin{equation}\label{eq:translated-rotation}
 \begin{aligned}
 V_{q,R}(g_1,g_2\kappa_\theta g_0)
 &=\rho^{-k}\big((f|_k M_\theta)|_k(I,g_0)\big)(Z_R)
 =\rho^{-k}(d+\ii c/\rho)^{-k}(f|_k M_\theta)(Z)\\
 &=\rho^{-k}(d+\ii c/\rho)^{-k}\det(I-B)^k
   e^{\ii k\theta}\widetilde f(E_\theta B E_\theta).
 \end{aligned}
\end{equation}
Replacing $e^{\ii\theta}$ in $E_\theta$ by $z$ with $|z|\le1$ gives
a symmetric product $\operatorname{diag}(1,z)B\operatorname{diag}(1,z)$
of norm at most $\|B\|_{\mathrm{op}}<1$.
Thus the last expression in \eqref{eq:translated-rotation} is the
boundary value of $z^k$ times a function holomorphic on a neighborhood
of the closed unit disk.
It follows that
\begin{equation}\label{eq:low-weights}
 \int_0^{2\pi}V_{q,R}(g_1,g_2\kappa_\theta g_0)e^{-\ii n\theta}\,
       \frac{d\theta}{2\pi}=0
 \qquad(g_0\in\SL_2(\R),\ n\in\Z,\ n<k).
\end{equation}
The weight projections are bounded, so no weight below $k$ occurs
in the closed span of the second-variable translates.
Since $k\ge10$, Bargmann's classification \cite{Bar47} shows
that every irreducible constituent is a holomorphic discrete
series of lowest weight $k_0\ge k$. This completes the proof.
\end{proof}

In particular, $V_{q,R}$ descends to $X_q\times X_q$.
For fixed $q$, a continuous function $V$ on $X_q\times X_q$,
an integer $\ell$ and a height $v>0$, define
\begin{equation}\label{eq:elliptic-functional}
 \mathcal{A}_{\ell}V(g_1,v)=\frac1q\int_0^q V(g_1,n(x)a(v))\,\e(-\ell x/q)\,dx .
\end{equation}
Since $n(q)\in\Gamma(q)$, this extracts the $\ell$th coefficient of the $q$-periodic function $x\mapsto V(g_1,n(x)a(v))$.

\begin{lemma}\label{lem:torsion-period}
Let $m,q\ge1$, $R\ge0$, $\tau=x+\ii y\in\Hh$ and $1/m\le h\le2/m$.
Put $w=Re^{\ii\theta}\sqrt{yh}$ and $g=n(x)a(y)\kappa_\theta$.
If $\gamma\in\SL_2(\Z)$ has bottom row $(c,d)$ and $z_0=(c\tau+d)/q$, then
\begin{equation}\label{eq:torsion-period}
 h^{k/2}e^{-2\pi mh}\Phi_m(\tau,z_0+w)
     =\big|\mathcal{A}_{m}V_{q,R}(a(q)\gamma g a(\rho),th)\big|.
\end{equation}
\end{lemma}

\begin{proof}
By \eqref{e_Phi_invariance} and $z_0=(c\tau+d)/q$, we have
\[
 \Phi_m(\tau,z_0+w)
   =\Phi_m\!\left(\gamma.\tau,\frac1q+\frac{w}{c\tau+d}\right).
\]
The rotation angle of $\gamma g$ is $\theta'=\theta-\arg(c\tau+d)$, and
\[
 \frac{w}{c\tau+d}=Re^{\ii\theta'}\sqrt{h\,\Im(\gamma.\tau)}.
\]
It suffices to prove \eqref{eq:torsion-period} for $\gamma=I$,
in which case $z_0=1/q$. By \eqref{eq:symplectic-action}, we see that
\begin{equation}\label{eq:first-rotation}
 (\kappa_\theta,I).(\ii I+RS)
 =\left(\begin{smallmatrix}\ii e^{-\ii\theta}&R\cos\theta\\R&\ii\end{smallmatrix}\right)
  \,\left(\begin{smallmatrix}e^{-\ii\theta}&\,-R\sin\theta\\0&1\end{smallmatrix}\right)^{-1}
 =\left(\begin{smallmatrix}\ii&Re^{\ii\theta}\\Re^{\ii\theta}&
                  \ii+R^2\sin\theta\,e^{\ii\theta}\end{smallmatrix}\right).
\end{equation}
Put $b_0=\Re w\,\Im w/y$. For $x_2\in\R$, applying
\eqref{eq:symplectic-action} to \eqref{eq:first-rotation} gives
\begin{equation}\label{eq:jacobi-point}
 \big(g,n(x_2-b_0)a(h)\big).(\ii I+RS)
 =\left(\begin{smallmatrix}\tau&\;w\\ w&\;x_2-b_0+\ii h+hR^2\sin\theta\,e^{\ii\theta}\end{smallmatrix}\right)
 =\left(\begin{smallmatrix}\tau&\;w\\w&\;x_2+\ii(h+(\Im w)^2/y)\end{smallmatrix}\right)
 =:Z.
\end{equation}
As $(a(\rho),a(\rho)).Z_R=\rho Z_R=\ii I+RS$ by
\eqref{e_Siegel_restriction}, we obtain
\begin{equation}\label{eq:Z-from-ZR}
 Z=\big(g a(\rho),n(x_2-b_0)a(h\rho)\big).Z_R.
\end{equation}

Since $\Im(1/q+w)=\Im w$, \eqref{e_Big_Phi} and \eqref{e_FJ_expansion} give
\begin{equation}\label{eq:jacobi-extraction}
 \begin{aligned}
 h^{k/2}e^{-2\pi mh}\Phi_m(\tau,1/q+w)
 &=(yh)^{k/2}e^{-2\pi m(h+(\Im w)^2/y)}|\phi_m(\tau,1/q+w)|\\
 &=(yh)^{k/2}\left|\int_0^1 F(Z+S/q)\,\e(-mx_2)\,dx_2\right|.
 \end{aligned}
\end{equation}
By \eqref{e_Fq} and $t=q\rho$, we have
\begin{equation}\label{eq:scaled-Z}
 F_q(qZ)=q^{-k}F(Z+S/q),\qquad
 qZ=\big(a(q)g a(\rho),n(q(x_2-b_0))a(th)\big).Z_R.
\end{equation}
Write $C,D$ for the lower blocks of the symplectic matrix acting on
$Z_R$ in \eqref{eq:scaled-Z}. From \eqref{e_Iwasawa_decomp_components}
we obtain
\begin{equation}\label{eq:slash-matrix}
 CZ_R+D=
 \left(\begin{smallmatrix}
  e^{-\ii\theta}/\sqrt{q\rho y}&\quad -R\sin\theta/\sqrt{q\rho y}\\
  0&\quad 1/\sqrt{q\rho h}
 \end{smallmatrix}\right).
\end{equation}
In particular, the determinant is independent of $x_2$ and
\begin{equation}\label{eq:slash-modulus}
 \det(CZ_R+D)=\frac{e^{-\ii\theta}}{q\rho\sqrt{yh}},\qquad
 \rho^{-k}|\det(CZ_R+D)|^{-k}=q^k(yh)^{k/2}.
\end{equation}
Now \eqref{e_Siegel_restriction} gives
\begin{equation}\label{eq:VR-evaluation}
 V_{q,R}\big(a(q)g a(\rho),n(q(x_2-b_0))a(th)\big)
 =q^{-k}\rho^{-k}\det(CZ_R+D)^{-k} F(Z+S/q).
\end{equation}
Under the substitution $x'=q(x_2-b_0)$, the resulting
integrand is $q$-periodic in $x'$ since $n(q)\in\Gamma(q)$
and $m\in\Z$.
Thus \eqref{eq:jacobi-extraction}--\eqref{eq:VR-evaluation}
yield
\[
 \begin{aligned}
 h^{k/2}e^{-2\pi mh}\Phi_m(\tau,1/q+w)
 &=\frac1q\left|\int_{-qb_0}^{q(1-b_0)}
 V_{q,R}(a(q)g a(\rho),n(x')a(th))\,\e(-mx'/q)\,dx'\right|\\
 &=\frac1q\left|\int_0^q
 V_{q,R}(a(q)g a(\rho),n(x')a(th))\,\e(-mx'/q)\,dx'\right|\\
 &=\big|\mathcal{A}_{m}V_{q,R}(a(q)g a(\rho),th)\big|.
 \end{aligned}
\]
The last equality is just \eqref{eq:elliptic-functional}, which proves
\eqref{eq:torsion-period} as desired.
\end{proof}

For fixed $q,R$, the height $v=th$ in \eqref{eq:torsion-period} ranges from $t/m$ to $2t/m$.
We use the following bound for the integral of $|\mathcal{A}_{m}V_{q,R}|^2$ over this interval and over $g_1\in X_q$ with $\htg(g_1)\ge H$. Its proof is given in Section~\ref{sec:principal}.

\begin{lemma}\label{lem:elliptic}
Let $m,q\ge1$, $R\ge0$, $N=\gcd(m,q)$ and $t=q\sqrt{1+R^2}$.
For every $H>0$ we have
\begin{equation}\label{eq:mode-norm}
 \int_{t/m}^{2t/m}\int_{\substack{g_1\in X_q\\ \htg(g_1)\ge H}}
       |\mathcal{A}_{m}V_{q,R}(g_1,v)|^2\,dg_1\,\frac{dv}{v}
 \ll_F \frac{t}{m}[\SL_2(\Z){:}\Gamma_0(N)]
           \sigma_0(m/N)^2\min(1,H^{-1}).
\end{equation}
\end{lemma}

We now use Lemmas~\ref{lem:torsion-period} and~\ref{lem:elliptic} to estimate the circle average \eqref{eq:circle}.

\begin{proposition}\label{prop:torsion}
For $N=\gcd(m,q)$ and $t=q\sqrt{1+R^2}$ we have
\begin{equation}\label{eq:torsion-circle-bound}
 C_{m,q}(R)\ll_F q^2\,\frac{t}{m}[\SL_2(\Z):\Gamma_0(N)]
                    \sigma_0(m/N)^2\omega(t).
\end{equation}
\end{proposition}

\begin{proof}
For each $\tau$, the points of order $q$ are represented by $z_0=(c\tau+d)/q$, where $(c,d)$ is the bottom row of a representative
$\gamma=\left(\begin{smallmatrix}a&b\\c&d\end{smallmatrix}\right)$ of $\Gamma_1(q)\backslash\SL_2(\Z)$.
Apply \eqref{eq:torsion-period} to each representative, with $g=n(x)a(y)\kappa_\theta$.
Put $g_1=a(q)\gamma g a(\rho)$.
The bottom rows of matrices in $\SL_2(\Z)$ are precisely the
primitive integral rows. Since every nonzero integral row is
a positive integer multiple of a primitive one,
\eqref{eq:height-and-iwasawa} gives
\begin{equation}\label{eq:shortest-row}
 \htg(g_1)^{-1}
 =\min_{(r,s)\in\Z^2\setminus\{(0,0)\}}\|(r,s)g_1\|_2^2.
\end{equation}
For the integral row $(0,\sqrt q)\gamma^{-1}a(q)^{-1}=(-c,qa)$ we have
\begin{equation}\label{eq:height-row}
 (-c,qa)g_1
 =(0,\sqrt q)n(x)a(y)\kappa_\theta a(\rho)
 =\sqrt{\frac qy}\left(-\sqrt\rho\sin\theta,
                        \frac{\cos\theta}{\sqrt\rho}\right),\qquad \rho=\sqrt{1+R^2}.
\end{equation}
Since $\rho\ge1$ and $t=q\rho$, by \eqref{eq:shortest-row}
and \eqref{eq:height-row} we obtain
$\htg(g_1)^{-1}\le\|(-c,qa)g_1\|_2^2\le\frac{q\rho}{y}=\frac ty$.
That is,
\begin{equation}\label{eq:height}
 \htg(g_1)\ge y/t.
\end{equation}
By \eqref{eq:cutoff-weight}, \eqref{eq:height} and the universal bound
$\htg(g_1)\ge\sqrt3/2$, the condition $t\le7Q$ implies
$t^3/(7^4m)\le\max\{1/7,y/t\}\le\htg(g_1)$.
Thus for each summand of \eqref{eq:circle} we have
\begin{equation}\label{eq:height-cutoff}
 \mathbf{1}_{\{t\le7Q\}}\le\mathbf{1}_{\{\htg(g_1)\ge H\}},
 \qquad H=\frac{t^3}{7^4m}.
\end{equation}
We may therefore enlarge the domain in \eqref{eq:circle}, since the integrand is nonnegative.

To unfold the sum in \eqref{eq:circle}, consider $\gamma_0\in\Gamma_1(q)$ with bottom-left entry $c_0$ and put $\gamma_* = a(q)\gamma_0a(q)^{-1}\in\SL_2(\Z)$.
Since $S\gamma_*S\equiv n(c_0/q)\pmod q$, \eqref{eq:graph-invariance} gives
\begin{equation}\label{eq:VR-translation}
 V_{q,R}(\gamma_*g_1,n(x)a(v))=V_{q,R}(g_1,n(x-c_0/q)a(v)).
\end{equation}
By \eqref{eq:elliptic-functional} and \eqref{eq:VR-translation},
the substitution $x'=x-c_0/q$ and $q$-periodicity give
\begingroup\small
\begin{equation}\label{eq:mode-translation}
 \mathcal{A}_{m}V_{q,R}(\gamma_*g_1,v)
 =\frac1q\int_0^q
 V_{q,R}(g_1,n(x-c_0/q)a(v))\,\e(-mx/q)\,dx
 =\e(-mc_0/q^2)\mathcal{A}_{m}V_{q,R}(g_1,v).
\end{equation}
\endgroup
Since $\gamma_*\in\SL_2(\Z)$ preserves height,
\eqref{eq:mode-translation} shows that the function
\begin{equation}\label{eq:unfolding-function}
 \Psi(g)=\mathbf{1}_{\{\htg(a(q)g a(\rho))\ge H\}}
          \big|\mathcal{A}_{m}V_{q,R}(a(q)g a(\rho),th)\big|^2
\end{equation}
is left $\Gamma_1(q)$-invariant for each fixed $h$.

In the following sums, $\gamma$ runs over $\Gamma_1(q)\backslash\SL_2(\Z)$.
Since $\kappa_{\theta+\pi}=-\kappa_\theta$ and $\gamma\mapsto-\gamma$
permutes these cosets, $\sum_\gamma\Psi(\gamma g)$ is $\pi$-periodic in $\theta$.
Up to the boundary, $\tau\in\cF_1$ and $0\le\theta<\pi$ give a fundamental domain for $\SL_2(\Z)\backslash\SL_2(\R)$.
Thus, with $d\lambda(g)=d\mu(\tau)\,d\theta/(2\pi)$, we have
\begin{equation}\label{eq:torsion-unfolding}
 \int_{\cF_1}\!\!\int_0^{2\pi}\!
 \sum_\gamma
 \Psi(\gamma g)\,\tfrac{d\theta}{2\pi}\,d\mu(\tau)
 =2\int_{\SL_2(\Z)\backslash\SL_2(\R)}\!\!\sum_\gamma\Psi(\gamma g)\,d\lambda(g)
 =2\int_{\Gamma_1(q)\backslash\SL_2(\R)}\!\!\Psi(g)\,d\lambda(g).
\end{equation}
Let $dg$ be the invariant probability measure on $\Gamma_1(q)\backslash\SL_2(\R)$.
Since $\operatorname{vol}_\lambda(\SL_2(\Z)\backslash\SL_2(\R))
=\frac12\operatorname{vol}(\cF_1)$, the two measures on
$\Gamma_1(q)\backslash\SL_2(\R)$ satisfy
\begin{equation}\label{eq:unfolding-volume}
 2\,d\lambda(g)=2\operatorname{vol}_\lambda(\Gamma_1(q)\backslash\SL_2(\R))\,dg
 =[\SL_2(\Z):\Gamma_1(q)]\operatorname{vol}(\cF_1)\,dg.
\end{equation}

Using \eqref{eq:torsion-period} and \eqref{eq:height-cutoff} in
\eqref{eq:circle}, we obtain from \eqref{eq:torsion-unfolding}
and \eqref{eq:unfolding-volume} that
\begin{equation}\label{eq:circle-unfolding}
 \begin{aligned}
 C_{m,q}(R)
 &\le\int_{1/m}^{2/m}\int_{\cF_1}\int_0^{2\pi}
 \sum_\gamma
 \Psi(\gamma g)\,\frac{d\theta}{2\pi}\,d\mu(\tau)\,\frac{dh}{h}\\
 &=[\SL_2(\Z):\Gamma_1(q)]\operatorname{vol}(\cF_1)
 \int_{1/m}^{2/m}\int_{\Gamma_1(q)\backslash\SL_2(\R)}
 \Psi(g)\,dg\,\frac{dh}{h}.
 \end{aligned}
\end{equation}
Since $a(q)^{-1}\Gamma(q)a(q)\subset\Gamma_1(q)$, we have a well-defined map
\begin{equation}\label{eq:quotient-map}
 X_q\longrightarrow\Gamma_1(q)\backslash\SL_2(\R),\qquad
 \Gamma(q)g_1\longmapsto\Gamma_1(q)a(q)^{-1}g_1a(\rho)^{-1}.
\end{equation}
Right translation by $g$ on $X_q$ induces right
translation by $a(\rho)g a(\rho)^{-1}$ on $\Gamma_1(q)\backslash\SL_2(\R)$.
Hence the pushforward of probability Haar measure on $X_q$ is the
invariant probability measure on $\Gamma_1(q)\backslash\SL_2(\R)$. Thus
\begin{equation}\label{eq:circle-lift}
 \int_{\Gamma_1(q)\backslash\SL_2(\R)}\Psi(g)\,dg
 =\int_{X_q}\Psi\big(a(q)^{-1}g_1a(\rho)^{-1}\big)\,dg_1
 =\int_{\substack{g_1\in X_q\\ \htg(g_1)\ge H}}
 \big|\mathcal{A}_{m}V_{q,R}(g_1,th)\big|^2\,dg_1.
\end{equation}
Substituting \eqref{eq:circle-lift} into \eqref{eq:circle-unfolding}
and changing variables $v=th$, with $dv/v=dh/h$, we obtain
\begin{equation}\label{eq:unfolded-circle}
 C_{m,q}(R)\le [\SL_2(\Z):\Gamma_1(q)]\operatorname{vol}(\cF_1)
 \int_{t/m}^{2t/m}\int_{\substack{g_1\in X_q\\ \htg(g_1)\ge H}}
    |\mathcal{A}_{m}V_{q,R}(g_1,v)|^2\,dg_1\,\frac{dv}{v}.
\end{equation}
Now \eqref{eq:mode-norm}, $[\SL_2(\Z):\Gamma_1(q)]\le q^2$ and
$\min(1,H^{-1})\ll\omega(t)$ give \eqref{eq:torsion-circle-bound}.
\end{proof}

\subsection{Proof of \texorpdfstring{\eqref{eq:norm-main}}{(\ref*{eq:norm-main})}}\label{sec:norm-proof}
Substituting \eqref{eq:torsion-circle-bound} into \eqref{eq:weighted-norm},
we obtain, with $N=\gcd(m,q)$,
\begin{equation}\label{eq:before-radial}
 m^{1-k}\|\phi_m\|^2
 \ll_F\sum_{q\ge1}[\SL_2(\Z):\Gamma_0(N)]\,\sigma_0(m/N)^2
 \frac{q^2}{m}\int_0^\infty t\,\omega(t)^2R\,dR,
\end{equation}
where
\begin{equation}\label{eq:radial-integral}
 \frac{q^2}{m}\int_0^\infty t\,\omega(t)^2R\,dR
 =\frac1m\int_q^\infty t^2\omega(t)^2\,dt
 =-\frac13\int_q^\infty\omega'(t)\,dt=\frac{\omega(q)}3.
\end{equation}
Here we used $t=q\sqrt{1+R^2}$ and $\omega(t)=m/(m+t^3)$.
Writing $q=Nj$ with $\gcd(j,m/N)=1$ and using
\[
 \sum_{\substack{j\ge1\\\gcd(j,m/N)=1}}\omega(Nj)
 \le\sum_{j\ge1}\omega(Nj)
 \le\frac1N\int_0^\infty\omega(t)\,dt\ll\frac{m^{1/3}}N,
\]
we obtain
\begin{equation}\label{eq:divisor-sum}
 m^{1-k}\|\phi_m\|^2
 \ll_F\!\sum_{q\ge1}[\SL_2(\Z){:}\Gamma_0(N)]\,\sigma_0(m/N)^2\omega(q)
 \ll m^{1/3}\sum_{N\mid m}
 \tfrac{[\SL_2(\Z){:}\Gamma_0(N)]}{N}\,\sigma_0(m/N)^2.
\end{equation}
Since $[\SL_2(\Z):\Gamma_0(N)]/N=\prod_{p\mid N}(1+p^{-1})$,
the factor at $p^a\Vert m$ in the divisor sum is
$(a+1)^2+(1+p^{-1})\sum_{j=1}^a j^2\le(a+1)^3$.
Taking the product gives
\begin{equation}\label{eq:divisor-bound}
 \sum_{N\mid m}\frac{[\SL_2(\Z):\Gamma_0(N)]}{N}\,
 \sigma_0(m/N)^2\le\sigma_0(m)^3.
\end{equation}
Combining \eqref{eq:divisor-sum} and \eqref{eq:divisor-bound} proves \eqref{eq:norm-main}.

\section{The Fourier coefficient at principal level}\label{sec:principal}

In this section, we prove Lemma~\ref{lem:elliptic}.
The height interval in \eqref{eq:mode-norm} can start as low as $1/m$,
as it does for $q=1$ and $R=0$.

\subsection{The strip estimate}\label{sec:strip}
Fix $H>0$ and use probability Haar measure on each copy of $X_q$.
In taking the following norms we restrict functions to the region
$\htg(g_1)\ge H$ without renormalizing the measure.
For $V$ on $X_q\times X_q$, put
\begin{equation}\label{eq:truncated-norm}
 \|V(\cdot,g_2)\|_H^2
 =\int_{\substack{g_1\in X_q\\ \htg(g_1)\ge H}}
    |V(g_1,g_2)|^2\,dg_1,\qquad
 \|V\|_{2,H}^2
 =\int_{X_q}\|V(\cdot,g_2)\|_H^2\,dg_2.
\end{equation}
The region $\htg(g_1)\ge H$ is invariant under left translation by
$\SL_2(\Z)$ and under right rotations.
In particular, the first-variable translations in \eqref{eq:graph-invariance}
act by isometries. The projection from $X_q$ to $\SL_2(\Z)\backslash\Hh$
sends its probability measure to normalized hyperbolic area, so the
region $\htg(g_1)\ge H$ has measure $3/(\pi H)$ for $H\ge1$.
The uniform bound \eqref{e_VR_infty_norm} therefore gives
\begin{equation}\label{eq:area}
 \|V_{q,R}\|_{2,H}^2\ll_F\min(1,H^{-1}).
\end{equation}

To estimate $\mathcal{A}_{m}V_{q,R}(g_1,v)$ for $t/m\le v\le2t/m$, we shall
apply the following lemma at height
\begin{equation}\label{eq:transferred-height}
 uv=\frac{mv}{N}\ge\frac{t}{N}\ge1.
\end{equation}

\begin{lemma}\label{lem:transfer}
Let $m,q\ge1$, $R\ge0$, $N=\gcd(m,q)$ and $u=m/N$.
For each $H>0$ there is a continuous function $W$ on $X_q\times X_q$
satisfying the rotation identity \eqref{eq:rotation} and
\begin{align}
 \mathcal{A}_{N}W(\cdot,v)&=\sqrt u\,\mathcal{A}_{m}V_{q,R}(\cdot,v/u)
           \qquad(v>0),\label{eq:transfer}\\
 \|W(\cdot,\gamma g)\|_H&=\|W(\cdot,g)\|_H
           \qquad(\gamma\in\Gamma_0(N),\ g\in\SL_2(\R)),\label{eq:invar}\\
 \|W\|_{2,H}&\le \sigma_0(u)\|V_{q,R}\|_{2,H}.\label{eq:cost}
\end{align}
\end{lemma}

We prove Lemma~\ref{lem:transfer} in Section~\ref{sec:proof-transfer}.

\begin{proof}[Proof of Lemma~\ref{lem:elliptic}]
By Lemma~\ref{lem:transfer} and \eqref{eq:rotation},
$W(g_1,g\kappa_\theta)=W(g_1\kappa_\theta,g)$.
Since the first-variable norm is invariant under right rotations,
\eqref{eq:invar} shows that $\|W(\cdot,g)\|_H^2$ descends to
$\Gamma_0(N)\backslash\Hh$.
In particular, $x\mapsto\|W(\cdot,n(x)a(v))\|_H^2$ has period one.
Applying Cauchy--Schwarz in \eqref{eq:elliptic-functional}, we get
\begin{equation}\label{eq:period-average}
 \|\mathcal{A}_{N}W(\cdot,v)\|_H^2
 \le\frac1q\int_0^q\|W(\cdot,n(x)a(v))\|_H^2\,dx
 =\int_0^1\|W(\cdot,n(x)a(v))\|_H^2\,dx.
\end{equation}
By \eqref{eq:transfer} and \eqref{eq:period-average},
\begin{equation}\label{eq:strip-bound}
 \begin{aligned}
 &\int_{t/m}^{2t/m}\!\!\|\mathcal{A}_{m}V_{q,R}(\cdot,v)\|_H^2\,\frac{dv}{v}
 =\frac1u\int_{t/N}^{2t/N}\!\!\|\mathcal{A}_{N}W(\cdot,v)\|_H^2\,\frac{dv}{v}\\
 &\qquad\le\frac1u\int_{t/N}^{2t/N}\!\!\int_0^1
 \|W(\cdot,n(x)a(v))\|_H^2\,dx\,\frac{dv}{v}
 \ll\frac{t}{m}[\SL_2(\Z):\Gamma_0(N)]\,\|W\|_{2,H}^2.
 \end{aligned}
\end{equation}
For the last inequality in \eqref{eq:strip-bound}, omit the boundary
of measure zero and consider the strip
\begin{equation}\label{eq:strip-region}
 \mathcal S_{N,t}
 =\left\{x+\ii v\in\Hh:0<x<1,\quad t/N<v<2t/N\right\}.
\end{equation}
If $\gamma\in\Gamma_0(N)$ has bottom row $(c,d)$ with $c\ne0$,
then on the strip $\mathcal S_{N,t}$ we have, by \eqref{eq:transferred-height},
\begin{equation}\label{eq:strip-height}
 \Im\big(\gamma.(x+\ii v)\big)
 =\frac{v}{|c(x+\ii v)+d|^2}\le\frac{1}{c^2v}<1\le\frac tN.
\end{equation}
Such a $\gamma$ sends the strip below its lower edge. When $c=0$,
$\gamma$ acts by an integer translation, which cannot identify two
distinct points with $0<x<1$. Thus $\mathcal S_{N,t}$ maps injectively
to $\Gamma_0(N)\backslash\Hh$. Moreover, on the strip $\mathcal S_{N,t}$,
\begin{equation}\label{eq:strip-measure}
 dx\,\frac{dv}{v}=v\,\frac{dx\,dv}{v^2}
 \le\frac{2t}{N}\,\frac{dx\,dv}{v^2}.
\end{equation}
Since $N\mid q$, we have $\Gamma(q)\subset\Gamma_0(N)$.
The projection from $X_q$ to $\Gamma_0(N)\backslash\Hh$
sends its probability measure to normalized hyperbolic area.
Hence, by \eqref{eq:strip-measure}, \eqref{eq:truncated-norm} and $uN=m$,
\[
 \begin{aligned}
 &\frac1u\int_{\mathcal S_{N,t}}
 \|W(\cdot,n(x)a(v))\|_H^2\,\frac{dx\,dv}{v}
 \le\frac{2t}{uN}\int_{\Gamma_0(N)\backslash\Hh}
 \|W(\cdot,n(x)a(v))\|_H^2\,\frac{dx\,dv}{v^2}\\
 &\quad=\frac{2t}{uN}\operatorname{vol}(\Gamma_0(N)\backslash\Hh)
 \|W\|_{2,H}^2
 \ll\frac{t}{m}[\SL_2(\Z):\Gamma_0(N)]\,\|W\|_{2,H}^2.
 \end{aligned}
\]
Now \eqref{eq:cost} and \eqref{eq:area} prove \eqref{eq:mode-norm}.
\end{proof}

\begingroup
\setlength{\abovedisplayskip}{.3\baselineskip plus 3pt minus .75pt}
\setlength{\belowdisplayskip}{\abovedisplayskip}
\subsection{A local operator estimate}\label{sec:local}
We fix notation for the proof of Lemma~\ref{lem:transfer}.
Recall from Section~\ref{sec:notation} that $G=\GL_2$, $N=\gcd(m,q)$
and $u=m/N$. Put
\begin{equation}\label{eq:delta-u}
 \delta_u=\operatorname{diag}(1,u^{-1})\in G(\Q),\qquad
 \delta_{u,\text{fin}}=(\delta_u)_{p<\infty}\in G(\A_{\text{fin}}).
\end{equation}
For each prime $p$, let $K_p=G(\Z_p)$.
We use the formula for $n(x)$ in \eqref{e_Iwasawa_decomp_components}
also over $\Q_p$, $\A_{\text{fin}}$ and $\A$.
Normalize $v_p$ by $v_p(p)=1$, with $v_p(0)=\infty$, and put
$|x|_p=p^{-v_p(x)}$. We choose Haar measures on $G(\Q_p)$ and
$\Q_p$ so that $\operatorname{vol}(K_p)=\operatorname{vol}(\Z_p)=1$.
Averages over compact subgroups of $G(\Q_p)$ use Haar probability.

Let $\psi$ be the standard additive character of $\Q\backslash\A$
with $\psi_\infty(x)=\e(x)$. Since $\psi_p$ has conductor $\Z_p$,
for $\xi\in\Z_p^\times$ and any integer $j\ge0$ we have
\begin{equation}\label{eq:character-orthogonality}
 \int_{\Z_p}\psi_p(\xi r/p^j)\,dr=
 \begin{cases}
  1,&j=0,\\
  0,&j>0.
 \end{cases}
\end{equation}

For a unitary representation $\pi$ of $G(\Q_p)$ on a Hilbert space $\mathcal H_\pi$
and a finite measure $\nu$ on $G(\Q_p)$, put
\begin{equation}\label{eq:local-operator-norm}
 \pi(\nu)v=\int_{G(\Q_p)}\pi(g)v\,d\nu(g),\qquad
 \|\pi(\nu)\|=\sup_{0\ne v\in\mathcal H_\pi}
 \frac{\|\pi(\nu)v\|_{\mathcal H_\pi}}{\|v\|_{\mathcal H_\pi}}.
\end{equation}
We omit $G(\Q_p)$ in subsequent integrals against $\nu$.
Inner products are linear in the first variable, and $T^*$ denotes
the Hilbert space adjoint of $T$.

For both $p\mid q$ and $p\nmid q$ we shall use the weight
\begin{equation}\label{eq:local-weight}
 w(g)=|\det g|_p^{1/2}\|g e_1\|_p^{-1},\quad
 e_1=(1,0)^{\mathrm T},\quad \|(x,y)^{\mathrm T}\|_p=\max(|x|_p,|y|_p).
\end{equation}
Since $\SL_2(\Z_p)$ acts transitively on the primitive columns of
$\Z_p^2$, the image of Haar probability under $k_p\mapsto k_pe_1$
is normalized additive measure on these columns. It is $K_p$-invariant.
Hence the average
\begin{equation}\label{eq:weight-average}
 \int_{\SL_2(\Z_p)}w(k_p^{-1}gk_p)\,dk_p
 =|\det g|_p^{1/2}\int_{\SL_2(\Z_p)}\|gk_pe_1\|_p^{-1}\,dk_p
\end{equation}
is bi-$K_p$-invariant and unchanged by nonzero scalar multiplication.
By the elementary divisor theorem, $g^{-1}\in(\det g)^{-1}K_p gK_p$.
Thus the averages for $g$ and $g^{-1}$ coincide. For any positive
finite compactly supported measure $\nu$ invariant under conjugation
by $\SL_2(\Z_p)$, integration gives
\begin{equation}\label{eq:weight-symmetry}
 \nu(w):=\int w(g)\,d\nu(g)=\int w(g^{-1})\,d\nu(g).
\end{equation}

\begin{lemma}\label{lem:local-graph}
Let $\pi$ be a tempered unitary representation of $G(\Q_p)$ and
$\nu$ a positive finite compactly supported measure on $G(\Q_p)$
invariant under conjugation by $\SL_2(\Z_p)$. With $\nu(w)$ as in
\eqref{eq:weight-symmetry}, we have
\begin{equation}\label{eq:local}
 \|\pi(\nu)\|\le\nu(w).
\end{equation}
\end{lemma}

\begin{proof}
For $x\in G(\Q_p)$ write $xe_1=c k_p e_1$ with $c\in\Q_p^\times$
and $k_p\in\SL_2(\Z_p)$. Then
\begin{equation}\label{eq:weight-product}
 w(gx)=w(x)w(gk_p)=w(x)w(k_p^{-1}gk_p).
\end{equation}
By conjugation invariance and \eqref{eq:weight-symmetry},
\begin{equation}\label{eq:weight-eigenfunction}
 \int w(g^{\pm1}x)\,d\nu(g)
 =w(x)\int w(k_p^{-1}g^{\pm1}k_p)\,d\nu(g)=w(x)\nu(w).
\end{equation}
Let $\lambda$ be the left regular representation of $G(\Q_p)$.
For $\varphi\in C_c(G(\Q_p))$, Cauchy--Schwarz and
\eqref{eq:weight-eigenfunction} give
\begin{equation}\label{eq:schur-pointwise}
 |\lambda(\nu)\varphi(x)|^2
 \le \nu(w)w(x)\int\frac{|\varphi(g^{-1}x)|^2}{w(g^{-1}x)}\,d\nu(g).
\end{equation}
Integrating in $x$, substituting $x=gy$ and using
\eqref{eq:weight-eigenfunction} again, we obtain
\begin{equation}\label{eq:schur-integrated}
 \|\lambda(\nu)\varphi\|_2^2
 \le \nu(w)\int\frac{|\varphi(y)|^2}{w(y)}
        \left(\int w(gy)\,d\nu(g)\right)dy
 =\nu(w)^2\|\varphi\|_2^2.
\end{equation}
Since $C_c(G(\Q_p))$ is dense in $L^2(G(\Q_p))$, we have
$\|\lambda(\nu)\|\le\nu(w)$.

By temperedness, $\pi$ is weakly contained in $\lambda$
\cite[\S2.4]{Oh02}. For finite Radon measures, the bound
$\|\pi(\nu)\|\le\|\lambda(\nu)\|$ follows by approximation
\cite[Lemma~(1.23)]{Eym64}. Let $e_{K'}$ denote Haar probability
on a compact open subgroup $K'\subset K_p$. For $v\in\mathcal H_\pi$,
as $K'$ shrinks to the identity,
\begin{equation}\label{eq:strong-averages}
 \|\pi(e_{K'})v-v\|_{\mathcal H_\pi}
 \le\sup_{g\in K'}\|\pi(g)v-v\|_{\mathcal H_\pi}\longrightarrow0.
\end{equation}
Since $\nu*e_{K'}$ has an $L^1$ density, weak containment gives
\begin{equation}\label{eq:weak-containment}
 \|\pi(\nu)\pi(e_{K'})\|=\|\pi(\nu*e_{K'})\|\le\|\lambda(\nu*e_{K'})\|
 \le\|\lambda(\nu)\|\le\nu(w).
\end{equation}
Applying \eqref{eq:weak-containment} to $v$ and passing to the limit
by \eqref{eq:strong-averages} proves \eqref{eq:local}.
\end{proof}

\subsection{Construction of the finite operators}\label{sec:lowering}
To prove Lemma~\ref{lem:transfer}, we construct $W$ by finite adelic
right translations in the second variable. Put
\begin{equation}\label{eq:adelic-quotient}
 \mathcal X=G(\Q)\backslash G(\A)/(\R_{>0}I),\qquad
 K(q)=\ker\big(G(\widehat{\Z})\longrightarrow G(\Z/q\Z)\big).
\end{equation}
Write $K(q)_p$ for the factor of $K(q)$ at $p$.
By strong approximation for $\SL_2$, the fibers of the determinant
map give the decomposition \cite[pp.~12--13]{Art81}
\begin{equation}\label{eq:adelic-components}
 \mathcal X/K(q)\simeq\bigsqcup_{a\in(\Z/q\Z)^\times}X_q .
\end{equation}
A right $K(q)$-invariant function descends to $\mathcal X/K(q)$,
where we restrict it to the copy of $X_q$ above $1$, represented by
$(g,1_{\text{fin}})$, $g\in\SL_2(\R)$. Normalize the invariant measure
on $\mathcal X$ so that the preimage of this component has mass one.
Extend $V_{q,R}$ by zero to the other components in the second variable.
Its pullback $f$ to $X_q\times\mathcal X$ is bounded and continuous since
the components are open and closed. With $\mathcal X$ in the second
variable of \eqref{eq:truncated-norm} and $\langle\, ,\,\rangle_{2,H}$
the associated inner product, we have
\begin{equation}\label{eq:extension-norm}
 \|f\|_{2,H}=\|V_{q,R}\|_{2,H}.
\end{equation}

To pass from \eqref{eq:classical-constant-term} to the adelic constant
term of $f$, note that unipotent translation preserves determinant
components. By right $K(q)$-invariance it suffices to evaluate the
constant term at $\alpha^{-1}(g,1_{\text{fin}})$ with
$\alpha\in G(\Q)$ and $g\in\SL_2(\R)$.
Choose $\gamma\in\SL_2(\Z)$ with $\gamma.\infty=\alpha.\infty$. Then
\begin{equation}\label{eq:cusp-conjugation}
 \gamma^{-1}\alpha=\left(\begin{smallmatrix}a&*\\0&d\end{smallmatrix}\right),
 \qquad \alpha n(x)\alpha^{-1}=\gamma n((a/d)x)\gamma^{-1}.
\end{equation}
We use the fundamental domain $[0,q)\times q\widehat{\Z}$ for
$\Q\backslash\A$, with
\begin{equation}\label{eq:adelic-domain}
 \A_{\text{fin}}=\Q+q\widehat{\Z},\qquad
 \Q\cap q\widehat{\Z}=q\Z,\qquad
 \operatorname{vol}(q\widehat{\Z})=q^{-1}.
\end{equation}
Multiplication by $a/d$ preserves Haar probability on $\Q\backslash\A$
and $\gamma_{\text{fin}}n(q\widehat{\Z})\gamma_{\text{fin}}^{-1}\subset K(q)$.
Hence \eqref{eq:cusp-conjugation} and \eqref{eq:classical-constant-term} give
\begin{equation}\label{eq:adelic-constant-term}
 \int_{\Q\backslash\A} f\big(g_1,n(x)\alpha^{-1}(g,1_{\text{fin}})\big)\,dx
 =\frac1q\int_0^q V_{q,R}(g_1,\gamma n(x)\gamma^{-1}g)\,dx=0.
\end{equation}

Write $\mathcal R$ for finite right translation on $\mathcal X$
and $\mathcal R_p$ for its restriction to $G(\Q_p)$.
For $k_{\text{fin}}\in\SL_2(\widehat{\Z})$ choose $\gamma\in\SL_2(\Z)$
lifting $k_{\text{fin}}\bmod q$. Right translation by $k_{\text{fin}}$
acts on the component above $1$ by $g_2\mapsto\gamma^{-1}g_2$.
By \eqref{eq:graph-invariance},
\begin{equation}\label{eq:graph-translation}
 V_{q,R}(g_1,\gamma^{-1}g_2)=V_{q,R}(S\gamma Sg_1,g_2),\qquad
 S=\left(\begin{smallmatrix}0&1\\1&0\end{smallmatrix}\right).
\end{equation}
Let $U(k_{\text{fin}})$ act in the first variable by precomposition with $g_1\mapsto S\gamma Sg_1$. Then
\begin{equation}\label{eq:unitary}
 \mathcal R(k_{\text{fin}})f=U(k_{\text{fin}})f.
\end{equation}
Here $U(k_{\text{fin}})$ is independent of the lift since
$S\Gamma(q)S=\Gamma(q)$. It acts unitarily in the first variable
since $S\gamma S$ normalizes $\Gamma(q)$ and preserves height and measure.

For $p\nmid u$ take $T_p=\mathcal R_p(\delta_u)$ with $\delta_u$
as in \eqref{eq:delta-u}. If $p\nmid qu$, then $\delta_u\in K_p=K(q)_p$,
so
\begin{equation}\label{eq:Tp-trivial}
 T_pf=\mathcal R_p(\delta_u)f=f.
\end{equation}
For $p^e\Vert u$ with $e\ge1$ put
\begin{equation}\label{eq:Tp}
 T_p=p^{e/2}\sum_{\substack{0\le j\le e\\\gcd(p^j,q)=1}}p^{-j}
      \int_{\Z_p}\mathcal R_p\!\left(n(r/p^j)
       \left(\begin{smallmatrix}p^{-j}&0\\0&p^j/u\end{smallmatrix}\right)\right)\,dr.
\end{equation}
\smallskip
\noindent\textit{1) The unramified case ($p\nmid q$).}
On $K_p$-fixed vectors, $T_p$ is a spherical Hecke operator.
To check its normalization, use elementary row operations to write
\begin{equation}\label{eq:spherical-cosets}
 \{A\in M_2(\Z_p):v_p(\det A)=e\}
 =\bigsqcup_{j=0}^e\;\bigsqcup_{r\bmod p^{e-j}}
 K_p\left(\begin{smallmatrix}p^j&-r\\0&u/p^j\end{smallmatrix}\right).
\end{equation}
Taking inverses gives the representatives
\begin{equation}\label{eq:inverse-cosets}
 \left(\begin{smallmatrix}p^j&-r\\0&u/p^j\end{smallmatrix}\right)^{-1}
 =n(r/p^j)\left(\begin{smallmatrix}p^{-j}&0\\0&p^j/u\end{smallmatrix}\right).
\end{equation}
Each residue class contributes $p^{e/2-j}p^{j-e}=p^{-e/2}$
in \eqref{eq:Tp}. Hence for every $K_p$-fixed vector $\varphi$,
\begin{equation}\label{eq:spherical-operator}
 T_p\varphi=p^{-e/2}\int_{\substack{A\in M_2(\Z_p)\\v_p(\det A)=e}}
       \mathcal R_p(A^{-1})\varphi\,d^\times A,
\end{equation}
where $d^\times A$ is Haar measure on $G(\Q_p)$.

\smallskip
\noindent\textit{2) The possibly ramified case ($p\mid q$).}
Only $j=0$ occurs in \eqref{eq:Tp}. Since $n(r)\delta_u=\delta_u n(r/u)$,
\begin{equation}\label{eq:ramified-operator}
 T_p=p^{e/2}\int_{\Z_p}\mathcal R_p(n(r)\delta_u)\,dr
 =p^{e/2}\mathcal R_p(\delta_u)\mathcal P_p,\qquad
 \mathcal P_p=p^{-e}\int_{p^{-e}\Z_p}\mathcal R_p(n(x))\,dx.
\end{equation}
Averaging over the compact subgroup $n(p^{-e}\Z_p)$ makes $\mathcal P_p$
the orthogonal projection onto its fixed vectors. Thus
\begin{equation}\label{eq:ramified-square}
 T_p^*T_p=p^e\mathcal P_p^*\mathcal R_p(\delta_u)^*
 \mathcal R_p(\delta_u)\mathcal P_p=p^e\mathcal P_p.
\end{equation}

Since the $T_p$ commute, \eqref{eq:Tp-trivial} gives
$\prod_p T_p=\prod_{p\mid qu}T_p$ on $K(q)$-fixed vectors.

\begin{lemma}\label{lem:mode-block}
With the above notation,
\begin{equation}\label{eq:Hecke-product-bound}
 \Big\|\Big(\prod_p T_p\Big) f\Big\|_{2,H}\le \sigma_0(u)\|f\|_{2,H}.
\end{equation}
\end{lemma}

\begin{proof}
The center of $G(\A)$ acts through $\Q^\times\backslash\A^\times/\R_{>0}
\simeq\widehat{\Z}^\times$, hence through $(\Z/q\Z)^\times$ on $K(q)$-fixed
vectors. For each resulting character $\chi$, we use the decomposition
\cite[Theorems~3.6--3.7]{Cog04}
\begin{equation}\label{eq:cuspidal-spectrum}
 L^2_{\mathrm{cusp}}(\mathcal X,\chi)
 =\widehat{\bigoplus}_{\pi}\,\pi,\qquad
 \pi\simeq\bigotimes\nolimits_v'\pi_v,
\end{equation}
where $\pi$ runs over the irreducible summands with multiplicity. Summing over $\chi$ gives
\begin{equation}\label{eq:cuspidal-decomposition}
 f=\sum_\pi f_\pi,\qquad
 \|f\|_{2,H}^2=\sum_\pi\|f_\pi\|_{2,H}^2.
\end{equation}
The projections in the second variable commute with right translations
and with first-variable operators. Thus $f_\pi$ is $K(q)$-fixed and
\eqref{eq:unitary} gives
\begin{equation}\label{eq:unitary-projection}
 \mathcal R(k_{\text{fin}})f_\pi=U(k_{\text{fin}})f_\pi
 \qquad(k_{\text{fin}}\in\SL_2(\widehat{\Z})).
\end{equation}

Fix $\pi$ with $f_\pi\ne0$. Since $\SL_2(\R)$ preserves each determinant
component, \eqref{eq:low-weights} holds for $f$ and hence for $f_\pi$.
As simple tensors span a dense subspace, some $\zeta$ in the tensor product
of the first-variable space and the finite factors gives a nonzero partial
inner product. This contraction intertwines the real actions. Thus,
for all $g_0\in\SL_2(\R)$ and all integers $n<k$,
\begin{equation}\label{eq:archimedean-weights}
 0\ne v_\infty=(\langle\,\cdot\,,\zeta\rangle\otimes\mathrm{id}_{\pi_\infty})f_\pi,\qquad
 \int_0^{2\pi}\pi_\infty(\kappa_\theta g_0)v_\infty e^{-\ii n\theta}
       \,\frac{d\theta}{2\pi}=0.
\end{equation}
Let $E$ be the closed span of the $\SL_2(\R)$-translates of $v_\infty$.
Conjugation by $J=\operatorname{diag}(1,-1)$ sends $\kappa_\theta$ to
$\kappa_{-\theta}$, so $E$ and $\pi_\infty(J)E$ are orthogonal.
Their sum is $G(\R)$-invariant since positive scalars act trivially. By irreducibility,
\begin{equation}\label{eq:archimedean-decomposition}
 \mathcal H_{\pi_\infty}=E\oplus\pi_\infty(J)E.
\end{equation}
Any nonzero closed $\SL_2(\R)$-invariant subspace of $E$ gives the
same decomposition and hence equals $E$ by orthogonality. As in Lemma~\ref{lem:restriction},
\eqref{eq:archimedean-weights} identifies $E$ as a holomorphic discrete
series of lowest weight $k_0\ge k$.
Since $\Q$ has one real place and $k_0\ge k\ge10$, Blasius
\cite[Theorem~1 and \S2.2]{Bla06} gives temperedness of $\pi_p$ at
every finite place. A local operator on $\pi_p$ acts as the identity
on the other tensor factors.

\smallskip
\noindent\textit{1) The unramified case.}
Let $p^e\Vert u$, $e\ge1$, and $p\nmid q$.
Since $f_\pi$ is $K_p$-fixed and nonzero, $\pi_p$ is unramified.
The measure in
\eqref{eq:spherical-operator} is bi-$K_p$-invariant.
By \eqref{eq:local-weight},
\begin{equation}\label{eq:coset-weight}
 w(A)=|u|_p^{1/2}|p^j|_p^{-1}=p^{j-e/2}
 \qquad\left(A\in K_p\left(\begin{smallmatrix}p^j&-r\\0&u/p^j\end{smallmatrix}\right)\right).
\end{equation}
Thus Lemma~\ref{lem:local-graph}, \eqref{eq:weight-symmetry}
and \eqref{eq:spherical-cosets} give
\begin{equation}\label{eq:spherical-bound}
 \|T_p|_{\pi_p^{K_p}}\|
 \le p^{-e/2}\int_{\substack{A\in M_2(\Z_p)\\v_p(\det A)=e}}
    w(A)\,d^\times A
 =p^{-e/2}\sum_{j=0}^e p^{e-j}p^{j-e/2}=e+1.
\end{equation}

\smallskip
\noindent\textit{2) The possibly ramified case.}
By \eqref{eq:ramified-square},
\begin{equation}\label{eq:projection}
 \Big\|\Big(\prod_{p\mid\gcd(q,u)} T_p\Big)f_\pi\Big\|_{2,H}^2
 =\langle\mathcal P f_\pi,f_\pi\rangle_{2,H},\qquad
 \mathcal P=\prod_{p\mid\gcd(q,u)}p^{v_p(u)}\mathcal P_p.
\end{equation}
For $k_{\text{fin}}\in\prod_{p\mid\gcd(q,u)}\SL_2(\Z_p)$, extended by
the identity elsewhere, \eqref{eq:unitary-projection} and unitarity
in the first variable give
\begin{equation}\label{eq:conjugation-invariance}
 \big\langle\mathcal R(k_{\text{fin}})^{-1}\mathcal P
       \mathcal R(k_{\text{fin}})f_\pi,f_\pi\big\rangle_{2,H}
 =\big\langle\mathcal P U(k_{\text{fin}})f_\pi,U(k_{\text{fin}})f_\pi
     \big\rangle_{2,H}
 =\langle\mathcal P f_\pi,f_\pi\rangle_{2,H}.
\end{equation}
Put
\begin{equation}\label{eq:averaged-operator}
 \overline{\mathcal P}=\int_{\prod_{p\mid\gcd(q,u)}\SL_2(\Z_p)}
 \mathcal R(k_{\text{fin}})^{-1}\mathcal P\mathcal R(k_{\text{fin}})
       \,dk_{\text{fin}}
 =\prod_{p\mid\gcd(q,u)}\overline{\mathcal P}_p,
\end{equation}
where, for $e=v_p(u)$,
\begin{equation}\label{eq:averaged-factors}
 \overline{\mathcal P}_p=\int_{\SL_2(\Z_p)}
 \pi_p(k_p)^{-1}(p^e\mathcal P_p)\pi_p(k_p)\,dk_p.
\end{equation}
By \eqref{eq:projection} and \eqref{eq:conjugation-invariance},
\begin{equation}\label{eq:averaged-projection}
 \Big\|\Big(\prod_{p\mid\gcd(q,u)}T_p\Big)f_\pi\Big\|_{2,H}^2
 =\langle\mathcal P f_\pi,f_\pi\rangle_{2,H}
 =\langle\overline{\mathcal P} f_\pi,f_\pi\rangle_{2,H}.
\end{equation}

By \eqref{eq:ramified-operator} and \eqref{eq:averaged-factors},
$\overline{\mathcal P}_p=\pi_p(\nu_p)$
for the positive compactly supported measure given by
\begin{equation}\label{eq:averaged-measure}
 \int\varphi(g)\,d\nu_p(g)
 =\int_{\SL_2(\Z_p)}\int_{p^{-e}\Z_p}
 \varphi(k_p^{-1}n(x)k_p)\,dx\,dk_p .
\end{equation}
By $x\mapsto-x$ and right invariance of $dk_p$,
\begin{equation}\label{eq:local-measure-symmetries}
 \int\varphi(g^{-1})\,d\nu_p(g)
 =\int\varphi(g)\,d\nu_p(g)
 =\int\varphi(h^{-1}gh)\,d\nu_p(g)
 \qquad(h\in\SL_2(\Z_p)).
\end{equation}
For $|x|_p=p^j>1$, the elementary divisors of $n(x)$ give
\begin{equation}\label{eq:Cartan-decomposition}
 n(x)=k'\operatorname{diag}(p^j,p^{-j})k'',\qquad k',k''\in K_p.
\end{equation}
As in \eqref{eq:weight-average}, $v=(v_1,v_2)^{\mathrm T}=k''k_pe_1$
is uniform on the primitive columns. By \eqref{eq:Cartan-decomposition},
\begin{equation}\label{eq:conjugate-weight}
 w(k_p^{-1}n(x)k_p)=\max(p^{-j}|v_1|_p,p^j|v_2|_p)^{-1}
 =p^{-j+\min(2j,v_p(v_2))}.
\end{equation}
For $i\ge1$, the proportion of these columns with $v_2\in p^i\Z_p$ is
$(1-p^{-1})p^{-i}/(1-p^{-2})=p^{-i}/(1+p^{-1})$, since then $v_1$ is a unit.
Consequently, by \eqref{eq:conjugate-weight},
\begin{equation}\label{eq:local-weight-average}
 \int_{\SL_2(\Z_p)} w(k_p^{-1}n(x)k_p)\,dk_p
 =p^{-j}\left(1+\sum_{i=1}^{2j}
       (p^i-p^{i-1})\frac{p^{-i}}{1+p^{-1}}\right)
 \le(1+2j)p^{-j}.
\end{equation}
Applying Lemma~\ref{lem:local-graph} to \eqref{eq:averaged-measure} gives
\begin{equation}\label{eq:averaged-bound}
 \|\overline{\mathcal P}_p\|\le\nu_p(w)
 \le 1+(1-p^{-1})\sum_{j=1}^e(1+2j)\le(e+1)^2.
\end{equation}

For $f_\pi$, the symmetry \eqref{eq:unitary-projection} gives
\eqref{eq:averaged-projection}. Hence \eqref{eq:averaged-operator}
and \eqref{eq:averaged-bound} imply
\begin{equation}\label{eq:common-prime-bound}
 \Big\|\Big(\prod_{p\mid\gcd(q,u)}T_p\Big)f_\pi\Big\|_{2,H}^2
 =\langle\overline{\mathcal P} f_\pi,f_\pi\rangle_{2,H}
 \le\Big(\prod_{p\mid\gcd(q,u)}(v_p(u)+1)^2\Big)\|f_\pi\|_{2,H}^2.
\end{equation}
The product on the left preserves $K_p$-invariance for every $p\nmid q$.
Applying \eqref{eq:spherical-bound} at the remaining primes dividing
$u$ and using unitarity at $p\nmid u$, we obtain
\begin{equation}\label{eq:Hecke-summand-bound}
 \Big\|\Big(\prod_p T_p\Big)f_\pi\Big\|_{2,H}
 \le\Big(\prod_{p^e\Vert u}(e+1)\Big)\|f_\pi\|_{2,H}
 =\sigma_0(u)\|f_\pi\|_{2,H}.
\end{equation}
Summing the squares in \eqref{eq:cuspidal-decomposition} proves
\eqref{eq:Hecke-product-bound}.
\end{proof}

\subsection{Proof of Lemma~\ref{lem:transfer}}\label{sec:proof-transfer}

We first show that $\big(\prod_p T_p\big)f$ is right $K(q)$-invariant.
For $p\nmid q$ this follows from \eqref{eq:Tp-trivial} and
\eqref{eq:spherical-operator}. For $p\mid q$ with $p\nmid u$,
$\delta_u\in K_p$ normalizes $K(q)_p$.

Suppose $p\mid\gcd(q,u)$. Then $N\Z_p=q\Z_p$ since $\gcd(u,q/N)=1$.
For $\gamma_p=\left(\begin{smallmatrix}a&b\\c&d\end{smallmatrix}\right)\in K_p$
with $c\in q\Z_p$ and for $r\in\Z_p$, we have
\begin{equation}\label{eq:local-factorization}
 \gamma_p n(r)\delta_u
 =n\left(\frac{ar+b}{cr+d}\right)\delta_u
 \left(\begin{smallmatrix}\det(\gamma_p)/(cr+d)&0\\uc&cr+d\end{smallmatrix}\right).
\end{equation}
Since $d\in\Z_p^\times$ and $p\mid q$, the denominators below are units.
For $r,s\in\Z_p$ we have
\begin{equation}\label{eq:local-isometry}
 \left|\frac{ar+b}{cr+d}-\frac{as+b}{cs+d}\right|_p
 =\left|\frac{\det(\gamma_p)(r-s)}{(cr+d)(cs+d)}\right|_p=|r-s|_p .
\end{equation}
Thus $r\mapsto(ar+b)/(cr+d)$ permutes the residue classes modulo
every power of $p$ and preserves Haar measure on $\Z_p$.
The last matrix in \eqref{eq:local-factorization} is congruent to
$\operatorname{diag}(a,d)$ modulo $q\Z_p$, independently of $r$.
By \eqref{eq:ramified-operator} and right $K(q)_p$-invariance of $f$,
\begin{equation}\label{eq:local-diagonal-action}
 \mathcal R_p(\gamma_p)T_pf=T_p\mathcal R_p(\operatorname{diag}(a,d))f.
\end{equation}
In particular, $T_pf$ is fixed by $K(q)_p$.

Restricting $\big(\prod_p T_p\big)f$ to $X_q$ in the second variable
defines $W$ independently of $H$. The translating elements lie in a
compact set meeting only finitely many cosets of the open subgroup
$K(q)$. Thus the product acts on $f$ by a finite linear combination of
translates, so $W$ is bounded and continuous.

For $\gamma\in\Gamma_0(N)$, write
$\gamma^{-1}=\left(\begin{smallmatrix}a&b\\c&d\end{smallmatrix}\right)$.
In $\mathcal X$ we have
$(\gamma g,1_{\text{fin}})=(g,\gamma_{\text{fin}}^{-1})$, so
\begin{equation}\label{eq:W-translation}
 W(\cdot,\gamma g)=
 \left[\mathcal R(\gamma_{\text{fin}}^{-1})\Big(\prod_p T_p\Big)f\right]
       \big(\cdot,(g,1_{\text{fin}})\big).
\end{equation}
To move the finite translation to $f$, take
$k_{\text{fin}}=(k_p)_p\in\SL_2(\widehat{\Z})$ with
\begin{equation}\label{eq:finite-lift}
 k_p=
 \begin{cases}
  \operatorname{diag}(a,a^{-1}),& p\mid\gcd(q,u),\\
  \delta_u^{-1}\gamma^{-1}\delta_u,&p\mid q,\ p\nmid u,\\
  I,&p\nmid q.
 \end{cases}
\end{equation}
If $p\mid\gcd(q,u)$, then $c\in N\Z_p=q\Z_p$, so $a$ is a unit
and $d\equiv a^{-1}\bmod q\Z_p$. Thus \eqref{eq:local-diagonal-action}
with $\gamma_p=\gamma^{-1}$ gives
\begin{equation}\label{eq:local-translation}
 \mathcal R_p(\gamma^{-1})T_pf=T_p\mathcal R_p(k_p)f.
\end{equation}
In the other two cases of \eqref{eq:finite-lift}, this follows from
$T_p=\mathcal R_p(\delta_u)$ and $K_p$-invariance of $T_pf$, respectively.

At $p\nmid qu$ both $\mathcal R_p(\gamma^{-1})$ and $T_p$ fix $f$.
Operators at distinct primes commute, so we may apply
\eqref{eq:local-translation} successively. By \eqref{eq:unitary},
\begin{equation}\label{eq:global-translation}
 \mathcal R(\gamma_{\text{fin}}^{-1})\Big(\prod_p T_p\Big)f
 =\Big(\prod_p T_p\Big)\mathcal R(k_{\text{fin}})f
 =\Big(\prod_p T_p\Big)U(k_{\text{fin}})f
 =U(k_{\text{fin}})\Big(\prod_p T_p\Big)f,
\end{equation}
since $U(k_{\text{fin}})$ acts only in the first variable.
By \eqref{eq:W-translation} and \eqref{eq:global-translation},
$W(\cdot,\gamma g)=U(k_{\text{fin}})W(\cdot,g)$,
which gives \eqref{eq:invar} by unitarity.
Finite translations commute with real right translations, so \eqref{eq:rotation} is preserved.
Restricting to one component does not increase the norm, so
\eqref{eq:Hecke-product-bound} of Lemma~\ref{lem:mode-block} and \eqref{eq:extension-norm} give \eqref{eq:cost}.

To prove \eqref{eq:transfer}, fix $g_1\in X_q$ and $v>0$.
For $\xi\in\Q$ and continuous $\varphi$ on $X_q\times\mathcal X$, put
\begin{equation}\label{eq:adelic-functional}
 \mathcal I_\xi(\varphi)=\int_{\Q\backslash\A}
 \varphi\big(g_1,n(x)(a(v),1_{\text{fin}})\big)
 \overline{\psi(\xi x)}\,dx.
\end{equation}
For $\ell\in\Z$ and $x=(x_\infty,x_{\text{fin}})\in[0,q)\times q\widehat{\Z}$,
we have
\begin{equation}\label{eq:finite-character}
 n(x_{\text{fin}})\in K(q),\qquad
 (\ell/q)x_{\text{fin}}\in\widehat{\Z},\qquad
 \psi((\ell/q)x)=\e(\ell x_\infty/q).
\end{equation}
For right $K(q)$-invariant $\varphi$, using \eqref{eq:adelic-domain}
and \eqref{eq:finite-character} in \eqref{eq:adelic-functional} gives
\begin{equation}\label{eq:adelic-fourier}
 \begin{aligned}
 \mathcal I_{\ell/q}(\varphi)
 &=\operatorname{vol}(q\widehat{\Z})\int_0^q
 \varphi\big(g_1,(n(x_\infty)a(v),1_{\text{fin}})\big)
 \e(-\ell x_\infty/q)\,dx_\infty\\
 &=\frac1q\int_0^q\big(\varphi|_{X_q\times X_q}\big)
 (g_1,n(x)a(v))\,\e(-\ell x/q)\,dx
 =\mathcal{A}_{\ell}\big(\varphi|_{X_q\times X_q}\big)(g_1,v).
 \end{aligned}
\end{equation}

Set $\xi=N/q$. At each $p\mid u$, we have $\xi\in\Z_p^\times$ since
$\gcd(u,q/N)=1$. View $s_p\in\Q_p$ as an adele supported at $p$.
For any continuous $\varphi$ on $X_q\times\mathcal X$, the substitution
$x'=x+s_p$ in \eqref{eq:adelic-functional} gives
\begin{equation}\label{eq:unipotent-translation}
 \mathcal I_\xi\big(\mathcal R_p(n(s_p))\varphi\big)
 =\psi_p(\xi s_p)\mathcal I_\xi(\varphi).
\end{equation}
Thus, for $p^e\Vert u$ with $e\ge1$, \eqref{eq:Tp},
\eqref{eq:character-orthogonality} and \eqref{eq:unipotent-translation} give
{\thickmuskip=2mu \thinmuskip=2mu
\begin{equation}\label{eq:local-Fourier-action}
 \mathcal I_\xi(T_p\varphi)
 =p^{e/2}\!\!\sum_{\substack{0\le j\le e\\\gcd(p^j,q)=1}}\!\!p^{-j}
 \left(\int_{\Z_p}\psi_p(\xi r/p^j)\,dr\right)
 \mathcal I_\xi\left(
 \mathcal R_p\!\left(\begin{smallmatrix}p^{-j}&0\\0&p^j/u\end{smallmatrix}\right)
 \varphi\right)
 =p^{e/2}\mathcal I_\xi\big(\mathcal R_p(\delta_u)\varphi\big).
\end{equation}
}
The factors at $p\nmid qu$ fix $f$ by \eqref{eq:Tp-trivial}, so
\begin{equation}\label{eq:finite-diagonal-translation}
 \Big(\prod_{p\mid qu}\mathcal R_p(\delta_u)\Big)f
 =\mathcal R(\delta_{u,\text{fin}})f.
\end{equation}
Using \eqref{eq:local-Fourier-action} at each $p\mid u$ and
$T_p=\mathcal R_p(\delta_u)$ elsewhere, we obtain from
\eqref{eq:adelic-fourier} and \eqref{eq:finite-diagonal-translation}
\begin{equation}\label{eq:global-Fourier-action}
 \begin{aligned}
 \mathcal{A}_{N}W(g_1,v)
 &=\mathcal I_\xi\left(\Big(\prod_p T_p\Big)f\right)
 =\Big(\prod_{p^e\Vert u}p^{e/2}\Big)
 \mathcal I_\xi\big(\mathcal R(\delta_{u,\text{fin}})f\big)\\
 &=\sqrt u\int_{\Q\backslash\A}
 f\big(g_1,n(x)(a(v),\delta_{u,\text{fin}})\big)
 \overline{\psi(\xi x)}\,dx.
 \end{aligned}
\end{equation}

Since $\delta_u^{-1}\in G(\Q)$ and $\sqrt u>0$, we have
in $\mathcal X$ by \eqref{eq:adelic-quotient}
{\thickmuskip=3mu \thinmuskip=2mu
\begin{equation}\label{eq:adelic-scaling}
 n(x)\!(a(v),\delta_{u,\text{fin}})
 =\delta_u^{-1}n(x)\!(a(v),\delta_{u,\text{fin}})
 =n(x/u)\bigl(\sqrt u\,a(v/u),1_{\text{fin}}\bigr)
 =n(x/u)\bigl(a(v/u),1_{\text{fin}}\bigr).
\end{equation}
}
The substitution $x=ux'$ preserves Haar probability on $\Q\backslash\A$.
Since $u\xi=m/q$, \eqref{eq:global-Fourier-action}
and \eqref{eq:adelic-scaling} give
\begin{align*}
 \mathcal{A}_{N}W(g_1,v)
 &=\sqrt u\int_{\Q\backslash\A}
 f\big(g_1,n(x')(a(v/u),1_{\text{fin}})\big)
 \overline{\psi((m/q)x')}\,dx'\\
 &=\frac{\sqrt u}{q}\int_0^q
 V_{q,R}\big(g_1,n(x')a(v/u)\big)\,\e(-mx'/q)\,dx'
 =\sqrt u\,\mathcal{A}_{m}V_{q,R}(g_1,v/u),
\end{align*}
by \eqref{eq:adelic-fourier} at height $v/u$ and \eqref{eq:elliptic-functional}.
This proves \eqref{eq:transfer} as desired.

\endgroup

\section*{Acknowledgements}

Shaoyun Yi is supported by the Fundamental Research Funds for the Central Universities (No.~20720260221).

\section*{AI Use Disclosure}

We began by asking whether automorphic representation theory could
improve the unconditional bounds for Fourier coefficients of Siegel
cusp forms of degree two. Kohnen's work \cite{Koh92,Koh93b} led us to
focus on the Petersson norms of individual Fourier--Jacobi coefficients.
The use of torsion points in \cite[\S3]{LW26} led us to average over
their neighborhoods to estimate Petersson norms. In pursuing this approach, we used OpenAI Codex interactively to develop and check parts of the proof, search the literature, and draft and revise the manuscript. We take full responsibility for the mathematical arguments and the manuscript.

\end{document}